\documentclass[11pt]{article}
\usepackage[a4paper,margin=2.6cm]{geometry}
\usepackage{amsmath,amssymb,amsthm,mathtools}
\usepackage{graphicx,booktabs,enumitem,xcolor,array}
\usepackage[ruled,vlined,linesnumbered]{algorithm2e}
\usepackage[numbers,sort&compress]{natbib}
\usepackage[colorlinks=true,linkcolor=blue!50!black,citecolor=green!35!black,urlcolor=blue!50!black]{hyperref}

\newtheorem{theorem}{Theorem}[section]
\newtheorem{lemma}[theorem]{Lemma}
\newtheorem{proposition}[theorem]{Proposition}
\newtheorem{corollary}[theorem]{Corollary}
\theoremstyle{definition}
\newtheorem{definition}[theorem]{Definition}
\newtheorem{assumption}[theorem]{Assumption}
\newtheorem{example}[theorem]{Example}
\theoremstyle{remark}
\newtheorem{remark}[theorem]{Remark}
\numberwithin{equation}{section}

\newcommand{\R}{\mathbb{R}}
\newcommand{\ip}[2]{\langle #1,#2\rangle}
\newcommand{\nrm}[1]{\|#1\|}
\newcommand{\Pj}[2]{P_{\Omega(#1)}\big(#2\big)}
\newcommand{\Fa}{F_\alpha}

\title{Second-order dynamical systems with fixed-time stability\\ for inverse quasi-variational inequality problems}
\author{Tran Van Nam\\[2pt]
	{\small Faculty of Applied Sciences, Ho Chi Minh City University of Technology and Engineering,}\\
	{\small Ho Chi Minh City, Vietnam}\\
	{\small Email: \texttt{namtv@hcmute.edu.vn}}}
\date{}

\begin{document}
\maketitle

\begin{abstract}
We propose and analyze two second-order dynamical systems for solving inverse quasi-variational inequality problems (IQVIPs) in ($\mathbb R^n$). The first system combines a projection-based residual of the IQVIP with an inertial term and a state-dependent gain. When the gain is constant, the system reduces to a heavy-ball-type dynamics with friction driven by the residual. We assume that the underlying operator is strongly monotone and calm at the solution, and locally Lipschitz continuous, while the moving constraint set satisfies a Lipschitz-type condition. Under these assumptions, we establish the existence and uniqueness of trajectories and prove that they reach the solution within an explicitly bounded time that is independent of the initial condition. In particular, neither global monotonicity nor global Lipschitz continuity of the operator is required. We also provide an example of a non-monotone operator satisfying our assumptions. Moreover, since the settling-time bound depends explicitly on the system gains, these gains can be chosen to guarantee convergence within any prescribed time.

The second system incorporates an additional extrapolated residual term, whose fixed-time stability, in the constant-coefficient case, follows from recent fixed-point results. We further investigate explicit and semi-implicit Euler discretizations with clipped adaptive step sizes, the latter yielding an inertial projection method. We establish global linear convergence for both schemes and a practical fixed-time convergence property over finite time horizons for the explicit Euler scheme. Since the semi-implicit scheme includes the classical projection method as a special case, its parameter tuning can recover the performance of the latter. Numerical experiments show that it matches the projection method on a well-conditioned problem while requiring substantially fewer iterations than both projection and first-order fixed-time methods on ill-conditioned instances. The experiments also illustrate the fixed-time convergence behavior of the continuous-time systems.
\end{abstract}



\section{Introduction}

Let $\ip{\cdot}{\cdot}$ and $\nrm{\cdot}$ denote the Euclidean inner product and norm in $\R^n$. Given a single-valued operator $f:\R^n\to\R^n$ and a set-valued mapping $\Omega:\R^n\rightrightarrows\R^n$ with nonempty, closed and convex values, the \emph{inverse quasi-variational inequality problem} (IQVIP) is to
\begin{equation}\label{eq:IQVIP}
\text{find } u^*\in\R^n \text{ such that }\quad f(u^*)\in\Omega(u^*)\quad\text{and}\quad \ip{u^*}{v-f(u^*)}\ge 0\quad \forall\, v\in\Omega(u^*).
\end{equation}
We denote by $S$ the solution set of \eqref{eq:IQVIP}. When $\Omega(u)\equiv\Omega$ is constant, \eqref{eq:IQVIP} becomes the inverse variational inequality problem (IVIP) \cite{HeLiu2006,HanHuangLu2017}; if moreover $f=G^{-1}$ for an invertible $G$, then $w=f(u)$ solves the classical variational inequality $\ip{G(w^*)}{v-w^*}\ge 0$ for all $v\in\Omega$. Inverse (quasi-)variational inequalities arise in economics and traffic management, where the decision variable (e.g., a toll or a price) is not the quantity that must satisfy the equilibrium constraints (e.g., a link flow) but rather generates it \cite{HeLiu2006,AusselGuptaMehra2013,ThanhVuong2025}. Gap functions and error bounds for IQVIPs were studied in \cite{AusselGuptaMehra2013}.

\paragraph{Dynamical systems for IQVIPs.} A continuous-time approach associates with \eqref{eq:IQVIP} an ordinary differential equation whose equilibria are exactly the solutions of \eqref{eq:IQVIP} and then studies the trajectories with Lyapunov techniques. For inverse variational inequality problems with a fixed constraint set $\Omega$, Zou et al.~\cite{Zou2016} introduced the projected neural network $\dot u(t)=-\sigma\big(f(u(t))-P_{\Omega}\big(f(u(t))-\alpha u(t)\big)\big)$. Its counterpart for IQVIPs, in which the constraint set $\Omega(u(t))$ depends on the state,
\begin{equation}\label{eq:nominal}
\dot u(t)=-\sigma\big(f(u(t))-\Pj{u(t)}{f(u(t))-\alpha u(t)}\big),\qquad \sigma,\alpha>0,
\end{equation}
was introduced by Dey and Reich~\cite{DeyReich2024}, who also established its global asymptotic and exponential stability under suitable assumptions. Trinh and Vuong~\cite{ThanhVuong2025} showed linear convergence of the associated projection algorithm under a more general moving-set condition and applied it to road pricing in traffic networks. Tran and Le~\cite{TranLe2026Opt} designed first-order modifications of \eqref{eq:nominal} with \emph{finite-time} and \emph{fixed-time} stability, building on the Lyapunov characterizations of Bhat and Bernstein~\cite{BhatBernstein2000} and Polyakov~\cite{Polyakov2012}; fixed-time dynamics had earlier been developed for optimization \cite{GargPanagou2021,Romero2020}, mixed variational inequalities \cite{Garg2021MVIP,Ju2022TCYB}, equilibrium problems \cite{Ju2023TNNLS} and monotone inclusions \cite{TranLe2024ASVAO,TranHaiAnVuong2024}.

\paragraph{Second-order dynamics.} Inertial dynamics such as the heavy ball with friction \cite{Polyak1964,Alvarez2000,AttouchGoudouRedont2000} and second-order forward--backward systems \cite{BotCsetnek2016,Vuong2021SICON} add a velocity variable and damping to a first-order flow; their discretizations lead to inertial (momentum) algorithms. Recently, Nguyen et al.~\cite{NguyenEtAl2026JSC} proposed second-order time-varying systems that find fixed points of Lipschitz operators in fixed time, and Tran, Le and Vuong \cite{TranLeVuong2026JOTA} used them for generalized inverse mixed variational inequalities. Second- and third-order systems with exponential convergence for the latter problems were studied in \cite{Tran2026second,Tran2026third}, and first-order finite- and predefined-time systems in \cite{Tran2026predefined}. For equilibrium problems, first- and second-order flows driven by the proximal residual were analysed in \cite{VuongStrodiot2020,VinhTranVuong2022}. Building on them, \cite{TranEP2026} proposed an autonomous second-order system with a state-dependent gain. The fixed-time analysis there relies on a quasi-contraction property of the proximal mapping at the solution. For IQVIPs, Hai, Trinh and Vuong \cite{HaiTrinhVuong2026} studied a second-order system driven by the projection residual and proved exponential convergence of its trajectories for strongly monotone and Lipschitz continuous operators; its discretization is an inertial projection algorithm, for which they proved linear convergence. Finite- and fixed-time convergence were not considered there. To the best of our knowledge, second-order dynamics with finite-, fixed- or predefined-time guarantees have not been developed for IQVIPs, where the constraint set moves with the unknown.

\paragraph{Contributions.} The main contributions of this paper are as follows.
\begin{enumerate}[label=(\roman*),leftmargin=*]
\item \emph{Two second-order fixed-time systems for IQVIPs.} We introduce two second-order systems: the system \eqref{eq:SODS} with constant coefficients and the system \eqref{eq:TV}, which contains an additional extrapolated residual term and whose coefficients may depend on time. The first system couples the projection residual
$\Fa(u)=f(u)-\Pj{u}{f(u)-\alpha u}$ with a velocity $v$ and a state-dependent gain $\psi$. When $\psi\equiv\kappa$ is constant, eliminating $v$ gives the heavy-ball equation $\ddot u+\kappa\theta\lambda\dot u+\kappa^2\theta \Fa(u)=0$.
\item \emph{Strong monotonicity and calmness only at the solution.} The analysis of \eqref{eq:SODS} uses strong monotonicity and calmness of $f$ \emph{at} a solution $u^*$ (Assumption~\ref{ass:B}), together with local Lipschitz continuity of $f$, instead of global strong monotonicity and global Lipschitz continuity. Example~\ref{ex:nonmonotone} gives a non-monotone $f$ that satisfies these conditions. Under them we derive a global error bound and a ``strong monotonicity at $u^*$'' property of the residual (Lemma~\ref{lem:key}).
\item \emph{Fixed-time and predefined-time stability with explicit constants.} Following the Lyapunov approach of \cite{TranEP2026}, we formulate the fixed-time argument directly in terms of a pair of constants $(\zeta,\ell)$ of the residual (Lemma~\ref{lem:key}), rather than through a quasi-contraction property. We use the exact smallest eigenvalue of the associated quadratic form, which relaxes the parameter condition of \cite{TranEP2026} by a factor of two (Remark~\ref{rem:QC}). We prove existence and uniqueness of global classical solutions and fixed-time convergence to $(u^*,0)$, with an explicit settling-time bound (Theorems~\ref{thm:wellposed} and~\ref{thm:fixedtime}). A simple choice of the gains makes any prescribed time $T_p>0$ an upper bound for the settling time (Corollary~\ref{cor:predefined}). For the second system \eqref{eq:TV} with constant coefficients, we obtain fixed-time stability from the fixed-point theory of \cite{NguyenEtAl2026JSC} (Theorem~\ref{thm:timevarying}).
\item \emph{Discretization.} We analyze explicit and semi-implicit Euler discretizations with clipped adaptive steps. The semi-implicit scheme is an inertial projection method for IQVIPs. With a constant step it has the form of the algorithm of \cite{HaiTrinhVuong2026} (Remark~\ref{rem:inertial}); here we allow clipped adaptive steps and impose strong monotonicity and calmness only at the solution. In \cite{TranEP2026}, only the explicit scheme was analysed and semi-implicit schemes were left as an open direction. We prove global linear convergence for both schemes with explicit rates (Theorem~\ref{thm:linear}) and a finite-horizon practical fixed-time property for the explicit Euler scheme (Theorem~\ref{thm:practical}).
\item \emph{Numerical illustration.} Experiments illustrate that the settling time is bounded uniformly with respect to the initial condition, compare the schemes with the projection method \cite{DeyReich2024,ThanhVuong2025} and the first-order fixed-time scheme \cite{TranLe2026Opt}, and illustrate the practical effect of the additive gain $k_0$. The semi-implicit scheme matches the projection method on a well-conditioned problem and needs far fewer iterations on ill-conditioned instances that lie outside our theory (for example, $440$ against $12861$).
\end{enumerate}

\paragraph{Comparison with existing results.} Table~\ref{tab:compare} summarizes how the present results relate to the existing dynamical approaches to IQVIPs. We emphasize four points.
\begin{enumerate}[label=(\alph*),leftmargin=*]
\item \emph{Weaker assumptions on $f$.} All results in \cite{DeyReich2024,ThanhVuong2025,TranLe2026Opt,HaiTrinhVuong2026} require $f$ to be strongly monotone and Lipschitz continuous on the whole space. We only need strong monotonicity and calmness at the solution, together with local Lipschitz continuity for the continuous-time results; Theorem~\ref{thm:linear} does not even need the latter. Example~\ref{ex:nonmonotone} is a non-monotone IQVIP that is covered by our results but by none of the cited ones. For the moving set we use the general Lipschitz-type condition \eqref{eq:moving}, as in \cite{ThanhVuong2025}, and not the special form $\Omega(u)=g(u)+K$ needed for the discrete result of \cite{DeyReich2024}.
\item \emph{Stronger convergence in continuous time.} The flows of \cite{DeyReich2024,HaiTrinhVuong2026} converge exponentially, so the time needed to reach a given accuracy grows like $\log\nrm{u_0-u^*}$. Our systems reach the solution exactly, within a time bound that does not depend on the initial condition and can be prescribed in advance (Corollary~\ref{cor:predefined}). Compared with the first-order fixed-time flows of \cite{TranLe2026Opt}, system \eqref{eq:SODS} adds inertia and damping, and its discretization is an inertial method.
\item \emph{A discretization that contains the projection method.} With a constant step, the semi-implicit scheme is an inertial projection method. Its momentum is $1-\tau\theta\lambda$; for $\tau\theta\lambda=1$ it is exactly the projection method of \cite{DeyReich2024,ThanhVuong2025} (Remark~\ref{rem:inertial}). Its global linear convergence (Theorem~\ref{thm:linear}) holds with clipped adaptive steps and under the pointwise assumptions above, whereas \cite{HaiTrinhVuong2026} treats constant parameters under global assumptions, and the step bound for the Euler scheme in \cite{TranLe2026Opt} depends on the initial point.
\item \emph{Numerical behaviour.} Because the semi-implicit scheme contains the projection method, tuning its two parameters can only match or improve the projection method. In Example~\ref{ex:num2}, a well-conditioned instance, the best momentum is zero and the two methods need the same number of iterations. On the ill-conditioned instances of Example~\ref{ex:num3}, the semi-implicit scheme needs far fewer iterations than the projection method and the first-order fixed-time scheme, and its advantage grows with the condition number. The clipped schemes converged from every tested initial point, whereas the unclipped first-order fixed-time scheme diverged from distant ones.
\end{enumerate}

\begin{table}[ht]
\centering
\caption{Dynamical approaches to IQVIPs. SM: strong monotonicity; Lip: Lipschitz continuity; PM: projection method $u_{i+1}=u_i-\tau\Fa(u_i)$.}\label{tab:compare}
\footnotesize
\setlength{\tabcolsep}{3pt}
\begin{tabular}{>{\raggedright\arraybackslash}p{2.3cm}>{\raggedright\arraybackslash}p{1.0cm}>{\raggedright\arraybackslash}p{3.7cm}>{\raggedright\arraybackslash}p{3.3cm}>{\raggedright\arraybackslash}p{4.2cm}}
\toprule
Work & Order & Assumptions on $f$ and $\Omega$ & Continuous time & Discrete time\\
\midrule
Dey--Reich \cite{DeyReich2024} & first & global SM and Lip; \eqref{eq:moving} & exponential stability & PM, linear convergence; only for $\Omega(u)=g(u)+K$\\[2pt]
Trinh--Vuong \cite{ThanhVuong2025} & first & global SM and Lip; \eqref{eq:moving} & --- & PM, linear convergence\\[2pt]
Tran--Le \cite{TranLe2026Opt} & first & global SM and Lip; \eqref{eq:moving} & finite-, fixed-time stability & forward Euler; step bound depends on $u_0$\\[2pt]
Hai--Trinh--Vuong \cite{HaiTrinhVuong2026} & second & global SM and Lip; a moving-set condition & exponential convergence & inertial PM with constant parameters, linear convergence\\[2pt]
This paper & second & SM and calmness at $u^*$, local Lip (non-monotone $f$ allowed); \eqref{eq:moving} & fixed- and predefined-time stability, explicit bound $T_{\max}$ & clipped explicit and semi-implicit (inertial) schemes, global linear convergence; contains PM; practical fixed time\\
\bottomrule
\end{tabular}
\end{table}

\paragraph{Organization.} Section~\ref{sec:prelim} collects preliminaries and key estimates. Section~\ref{sec:main} introduces the first second-order system, with constant coefficients, and proves its fixed-time and predefined-time stability. Section~\ref{sec:tv} studies the second system. Section~\ref{sec:disc} studies the discretizations. Section~\ref{sec:num} reports numerical experiments, and Section~\ref{sec:concl} concludes.

\section{Preliminaries}\label{sec:prelim}

\subsection{Projections and the residual of the IQVIP}

For a nonempty closed convex set $C\subseteq\R^n$, $P_C(x)=\arg\min_{y\in C}\nrm{y-x}$ denotes the metric projection onto $C$.

\begin{lemma}[{\cite[Chaps.~3--4]{BauschkeCombettes2017}}]\label{lem:proj}
Let $C\subseteq\R^n$ be nonempty, closed and convex and let $x,y\in\R^n$. Then
\begin{enumerate}[label=(\alph*)]
\item $p=P_C(x)$ if and only if $p\in C$ and $\ip{x-p}{w-p}\le 0$ for all $w\in C$;
\item $\ip{P_C(x)-P_C(y)}{x-y}\ge\nrm{P_C(x)-P_C(y)}^2$; in particular $\nrm{P_C(x)-P_C(y)}\le\nrm{x-y}$.
\end{enumerate}
\end{lemma}

For $\alpha>0$ we define the \emph{residual}
\begin{equation}\label{eq:residual}
\Fa(u):=f(u)-\Pj{u}{f(u)-\alpha u},\qquad u\in\R^n .
\end{equation}

\begin{proposition}[{\cite{DeyReich2024}; see also \cite[Remark~2.1]{TranLe2026Opt}}]\label{prop:zero}
Let $\Omega$ have nonempty, closed and convex values and let $\alpha>0$. Then $u^*\in S$ if and only if $\Fa(u^*)=0$.
\end{proposition}

This follows directly from Lemma~\ref{lem:proj}(a) applied with $C=\Omega(u^*)$ and $x=f(u^*)-\alpha u^*$.
\subsection{Standing assumptions}

\begin{assumption}\label{ass:A}
\begin{enumerate}[label=(A\arabic*),leftmargin=*]
\item $\Omega(u)$ is nonempty, closed and convex for every $u\in\R^n$, and there is $\mu\ge0$ such that
\begin{equation}\label{eq:moving}
\nrm{P_{\Omega(u)}(w)-P_{\Omega(u')}(w)}\le\mu\nrm{u-u'}\qquad\forall\,u,u',w\in\R^n .
\end{equation}
\item $f$ is locally Lipschitz continuous on $\R^n$, i.e.\ Lipschitz continuous on every bounded subset of $\R^n$.
\end{enumerate}
\end{assumption}

Condition \eqref{eq:moving} is standard for IQVIPs and quasi-variational inequalities \cite{DeyReich2024,ThanhVuong2025}. The most common case is a moving set $\Omega(u)=g(u)+K$. In this case the identity $P_{g(u)+K}(w)=g(u)+P_K(w-g(u))$ is classical, and combining it with the triangle inequality and the nonexpansiveness of $P_K$ gives \eqref{eq:moving} with constant $2\mu$ when $g$ is $\mu$-Lipschitz; this is the bound usually stated in the literature (see, e.g., \cite[Lemma~4.2 and Remark~6]{Altangerel2025}). The next lemma shows that firm nonexpansiveness yields the sharper constant $\mu$. For completeness we include the short proof.

\begin{lemma}\label{lem:movingset}
Let $K\subseteq\R^n$ be nonempty, closed and convex, let $g:\R^n\to\R^n$ be $\mu$-Lipschitz continuous, and let $\Omega(u)=g(u)+K$. Then \eqref{eq:moving} holds with constant $\mu$.
\end{lemma}
\begin{proof}
 Fix $u$ and $w$. A point $p$ belongs to $\Omega(u)=g(u)+K$ if and only if $p-g(u)\in K$, and $\nrm{p-w}=\nrm{(p-g(u))-(w-g(u))}$. Hence minimizing $\nrm{p-w}$ over $p\in\Omega(u)$ is the same as minimizing $\nrm{q-(w-g(u))}$ over $q:=p-g(u)\in K$. Therefore
\begin{equation}\label{pt1bd2.4}
P_{\Omega(u)}(w)=g(u)+P_K\big(w-g(u)\big).
\end{equation}
 Fix $u,u',w\in\R^n$ and set
\[
\delta:=g(u)-g(u'),\qquad x:=w-g(u'),\qquad \Delta:=P_K(x-\delta)-P_K(x).
\]
Since $w-g(u)=x-\delta$, \eqref{pt1bd2.4} gives
\begin{equation}\label{pt3bd2.4}
P_{\Omega(u)}(w)-P_{\Omega(u')}(w)=g(u)+P_K(x-\delta)-g(u')-P_K(x)=\delta+\Delta .
\end{equation}
Lemma~\ref{lem:proj}(b), applied to the points $x-\delta$ and $x$, gives
\begin{align*}
\ip{P_K(x-\delta)-P_K(x)}{(x-\delta)-x} \ge \nrm{P_K(x-\delta)-P_K(x)}^2,
\end{align*}
which is equivalent to  
\begin{equation}\label{pt2bd2.4}
	 -\ip{\Delta}{\delta}\ge\nrm{\Delta}^2.
\end{equation}
 Expanding the square and using \eqref{pt2bd2.4},
\[
\nrm{\delta+\Delta}^2=\nrm{\delta}^2+2\ip{\delta}{\Delta}+\nrm{\Delta}^2\le\nrm{\delta}^2-2\nrm{\Delta}^2+\nrm{\Delta}^2=\nrm{\delta}^2-\nrm{\Delta}^2\le\nrm{\delta}^2 .
\]
Since $g$ is $\mu$-Lipschitz, $\nrm\delta\le\mu\nrm{u-u'}$. By \eqref{pt3bd2.4}, $$\nrm{P_{\Omega(u)}(w)-P_{\Omega(u')}(w)}=\nrm{\delta+\Delta}\le\mu\nrm{u-u'},$$
 which is \eqref{eq:moving}.
\end{proof}

\begin{remark}\label{rem:movingset}
The factor $\mu$ instead of $2\mu$ matters in the conditions below, because $\mu$ enters $\rho_\alpha$ in \eqref{eq:rho} additively. For instance, in Example~\ref{ex:nonmonotone} the sharp constant gives $\zeta\approx0.285$, whereas the bound $2\mu$ would give only $\zeta\approx0.035$.
\end{remark}

The following assumption is imposed only \emph{at a solution}.

\begin{assumption}\label{ass:B}
There exist $u^*\in S$ and constants $0<\beta\le L_*$ such that, for all $u\in\R^n$,
\begin{align}
\ip{f(u)-f(u^*)}{u-u^*}&\ge\beta\nrm{u-u^*}^2, \label{eq:smat}\\
\nrm{f(u)-f(u^*)}&\le L_*\nrm{u-u^*}. \label{eq:calm}
\end{align}
Moreover, $\alpha>0$ is chosen such that
\begin{equation}\label{eq:rho}
\rho_\alpha:=\sqrt{L_*^2-2\alpha\beta+\alpha^2}+\mu<\beta .
\end{equation}
\end{assumption}
Under Assumption~\ref{ass:B} we write
\begin{equation}\label{eq:zetaell}
\zeta:=\beta-\rho_\alpha>0,\qquad \ell:=L_*+\rho_\alpha .
\end{equation}

\begin{remark}\label{rem:B}
\begin{enumerate}[label=(\alph*),leftmargin=*]
\item The radicand in \eqref{eq:rho} equals $(\alpha-\beta)^2+L_*^2-\beta^2\ge0$, because \eqref{eq:smat}--\eqref{eq:calm} force $\beta\le L_*$. The quantity $\rho_\alpha$ is smallest at $\alpha=\beta$, where $\rho_\beta=\sqrt{L_*^2-\beta^2}+\mu$. Hence some $\alpha$ satisfies \eqref{eq:rho} if and only if $\sqrt{L_*^2-\beta^2}+\mu<\beta$.
\item If $f$ is globally $\beta$-strongly monotone and $L$-Lipschitz, then \eqref{eq:smat}--\eqref{eq:calm} hold at every point with $L_*=L$. Then \eqref{eq:rho} with $\alpha=\beta$ is exactly condition (8) of \cite{TranLe2026Opt}. Moreover, \eqref{eq:IQVIP} has a unique solution whenever $\sqrt{L^2-2\alpha'\beta+\alpha'^2}+\mu<\alpha'$ for some $\alpha'>0$, by \cite{DeyReich2024} (see also \cite[Theorem~2.2]{TranLe2026Opt}). If \eqref{eq:rho} holds for some $\alpha$, then this is satisfied with $\alpha'=\beta$, because $\rho_\beta\le\rho_\alpha<\beta$ by (a). Hence, in the global setting, \eqref{eq:rho} already guarantees existence and uniqueness. In the pointwise setting of Assumption~\ref{ass:B}, existence is assumed and uniqueness follows from Lemma~\ref{lem:key}(d).
\item Conditions \eqref{eq:smat}--\eqref{eq:calm} only compare $f(u)$ with $f(u^*)$, so they allow $f$ to be non-monotone away from $u^*$. The analogous relaxation for generalized inverse mixed variational inequalities, strong coupled monotonicity at a solution, was used in \cite{TranLeVuong2026JOTA}.
\end{enumerate}
\end{remark}
We provide some useful estimates below. These estimates are more general than those in {\cite[Lemma~2.3]{TranLe2026Opt}}, as they are established under the weaker Assumption~\ref{ass:B}.
\begin{lemma}[Key estimates]\label{lem:key} Assume that \eqref{eq:moving} and Assumption~\ref{ass:B} hold. Then, for all $u\in\R^n$,
\begin{enumerate}[label=(\alph*)]
\item $\nrm{\Pj{u}{f(u)-\alpha u}-\Pj{u^*}{f(u^*)-\alpha u^*}}\le\rho_\alpha\nrm{u-u^*}$;
\item $\ip{\Fa(u)}{u-u^*}\ge\zeta\nrm{u-u^*}^2$;
\item $\zeta\nrm{u-u^*}\le\nrm{\Fa(u)}\le\ell\nrm{u-u^*}$;
\item $S=\{u^*\}$.
\end{enumerate}
\end{lemma}
\begin{proof}
The estimates were proved in \cite[Lemma~2.3]{TranLe2026Opt} under global strong monotonicity and Lipschitz continuity of $f$. Since here \eqref{eq:smat}--\eqref{eq:calm} are only assumed at $u^*$, we check that the argument still works. Fix $u\in\R^n$ and write $e:=u-u^*$,
\[
p(u):=\Pj{u}{f(u)-\alpha u},\qquad p(u^*):=\Pj{u^*}{f(u^*)-\alpha u^*}.
\]

(a) We insert the intermediate point $\Pj{u}{f(u^*)-\alpha u^*}$, which uses the set $\Omega(u)$ and the argument at $u^*$. By the triangle inequality,
\begin{align*}
\nrm{p(u)-p(u^*)}
&\le\nrm{\Pj{u}{f(u)-\alpha u}-\Pj{u}{f(u^*)-\alpha u^*}}\\
&\quad+\nrm{\Pj{u}{f(u^*)-\alpha u^*}-\Pj{u^*}{f(u^*)-\alpha u^*}} .
\end{align*}
In the first term both projections are onto the same set $\Omega(u)$. By the nonexpansiveness in Lemma~\ref{lem:proj}(b), it is at most
\[
\nrm{(f(u)-\alpha u)-(f(u^*)-\alpha u^*)}=\nrm{f(u)-f(u^*)-\alpha e}.
\]
In the second term the same point is projected onto two different sets. By \eqref{eq:moving} with $w=f(u^*)-\alpha u^*$ and $u'=u^*$, it is at most $\mu\nrm e$. Hence
\begin{equation}\label{eq:keya1}
\nrm{p(u)-p(u^*)}\le\nrm{f(u)-f(u^*)-\alpha e}+\mu\nrm{e}.
\end{equation}
Now expand the square:
\[
\nrm{f(u)-f(u^*)-\alpha e}^2=\nrm{f(u)-f(u^*)}^2-2\alpha\ip{f(u)-f(u^*)}{e}+\alpha^2\nrm{e}^2 .
\]
By \eqref{eq:calm}, the first term is at most $L_*^2\nrm e^2$. By \eqref{eq:smat} and $\alpha>0$, the second term is at most $-2\alpha\beta\nrm e^2$. Therefore
\[
\nrm{f(u)-f(u^*)-\alpha e}^2\le(L_*^2-2\alpha\beta+\alpha^2)\nrm{e}^2 .
\]
The coefficient is nonnegative by Remark~\ref{rem:B}(a). Taking square roots and inserting the result into \eqref{eq:keya1} gives
\[
\nrm{p(u)-p(u^*)}\le\Big(\sqrt{L_*^2-2\alpha\beta+\alpha^2}+\mu\Big)\nrm{e}=\rho_\alpha\nrm e .
\]

(b) Since $u^*\in S$, Proposition~\ref{prop:zero} gives $\Fa(u^*)=0$, that is, $f(u^*)=p(u^*)$. Hence
\begin{equation}\label{eq:Fdecomp}
\Fa(u)=\Fa(u)-\Fa(u^*)=\big(f(u)-f(u^*)\big)-\big(p(u)-p(u^*)\big).
\end{equation}
Taking the inner product with $e$,
\[
\ip{\Fa(u)}{e}=\ip{f(u)-f(u^*)}{e}-\ip{p(u)-p(u^*)}{e}.
\]
The first term is at least $\beta\nrm e^2$ by \eqref{eq:smat}. By the Cauchy--Schwarz inequality and (a), the second term satisfies $\ip{p(u)-p(u^*)}{e}\le\nrm{p(u)-p(u^*)}\nrm e\le\rho_\alpha\nrm e^2$. Therefore
\[
\ip{\Fa(u)}{e}\ge\beta\nrm e^2-\rho_\alpha\nrm e^2=\zeta\nrm e^2 .
\]

(c) By (b) and the Cauchy--Schwarz inequality, $\zeta\nrm e^2\le\ip{\Fa(u)}{e}\le\nrm{\Fa(u)}\nrm e$. If $e\neq0$, dividing by $\nrm e$ gives $\zeta\nrm e\le\nrm{\Fa(u)}$; if $e=0$, the inequality is trivial. For the upper bound, by \eqref{eq:Fdecomp}, the triangle inequality, \eqref{eq:calm} and (a),
\[
\nrm{\Fa(u)}\le\nrm{f(u)-f(u^*)}+\nrm{p(u)-p(u^*)}\le L_*\nrm e+\rho_\alpha\nrm e=\ell\nrm e .
\]

(d) We know $u^*\in S$. Conversely, let $\bar u\in S$. By Proposition~\ref{prop:zero}, $\Fa(\bar u)=0$. The lower bound in (c) with $u=\bar u$ gives $\zeta\nrm{\bar u-u^*}\le0$. Since $\zeta>0$, we get $\bar u=u^*$. Hence $S=\{u^*\}$.
\end{proof}

\begin{lemma}\label{lem:LipF} Suppose that Assumption~\ref{ass:A} holds. If $f$ is $L_U$-Lipschitz continuous on a set $U\subseteq\R^n$, then $\Fa$ is $(2L_U+\alpha+\mu)$-Lipschitz continuous on $U$. In particular, $\Fa$ is locally Lipschitz continuous on $\R^n$.
\end{lemma}

\begin{proof}
	For $U=\R^n$ this is \cite[Lemma~2.4]{TranLe2026Opt}; we give the details,	since only points of $U$ are used. Fix $u,u'\in U$ and set
	\[
	w:=f(u)-\alpha u,\qquad w':=f(u')-\alpha u' .
	\]
 We insert the intermediate point $P_{\Omega(u)}(w')$,
	which uses the set $\Omega(u)$ and the argument $w'$. By the triangle inequality,
	\begin{equation}\label{eq:split}
		\nrm{P_{\Omega(u)}(w)-P_{\Omega(u')}(w')}
		\le \nrm{P_{\Omega(u)}(w)-P_{\Omega(u)}(w')}
		+\nrm{P_{\Omega(u)}(w')-P_{\Omega(u')}(w')} .
	\end{equation}
 By (A1), $\Omega(u)$ is nonempty,
	closed and convex, so Lemma~\ref{lem:proj}(b) gives
	\begin{equation}\label{pt1}
			\nrm{P_{\Omega(u)}(w)-P_{\Omega(u)}(w')}\le\nrm{w-w'}
		=\nrm{\big(f(u)-f(u')\big)-\alpha(u-u')}
		\le\nrm{f(u)-f(u')}+\alpha\nrm{u-u'} .
	\end{equation}
 By \eqref{eq:moving}, which holds
	for every point of $\R^n$ and in particular for $w'$,
	\begin{equation}\label{pt2}
	\nrm{P_{\Omega(u)}(w')-P_{\Omega(u')}(w')}\le\mu\nrm{u-u'} .
	\end{equation} 
	 Inserting \eqref{pt1} and \eqref{pt2} into \eqref{eq:split} gives
	\begin{equation}\label{eq:projdiff}
		\nrm{P_{\Omega(u)}(w)-P_{\Omega(u')}(w')}\le\nrm{f(u)-f(u')}+(\alpha+\mu)\nrm{u-u'} .
	\end{equation}
	By \eqref{eq:residual},
	$\Fa(u)-\Fa(u')=\big(f(u)-f(u')\big)-\big(P_{\Omega(u)}(w)-P_{\Omega(u')}(w')\big)$.
	The triangle inequality and \eqref{eq:projdiff} yield
	\[
	\nrm{\Fa(u)-\Fa(u')}\le 2\nrm{f(u)-f(u')}+(\alpha+\mu)\nrm{u-u'} .
	\]
	Since $u,u'\in U$, we have $\nrm{f(u)-f(u')}\le L_U\nrm{u-u'}$. Hence
	\begin{equation} \label{pt3} 
	\nrm{\Fa(u)-\Fa(u')}\le(2L_U+\alpha+\mu)\nrm{u-u'}\qquad\forall\,u,u'\in U .
	\end{equation} 
	The Lipschitz continuity of $f$ is used only in this last step and only
	for $u,u'\in U$. Lemma~\ref{lem:proj}(b) and \eqref{eq:moving} hold on all
	of $\R^n$. This is why the argument for $U=\R^n$ carries over to any subset.
	
	 Let $\bar u\in\R^n$ and
	$U:=\bar B(\bar u,1)$. Since $U$ is bounded, (A2) gives a constant $L_U$ such
	that $f$ is $L_U$-Lipschitz on $U$. By \eqref{pt3} , $\Fa$ is
	$(2L_U+\alpha+\mu)$-Lipschitz on this neighbourhood of $\bar u$. Since $\bar u$
	is arbitrary, $\Fa$ is locally Lipschitz continuous on $\R^n$.
\end{proof}
\begin{example}[A non-monotone operator satisfying Assumption~\ref{ass:B}]\label{ex:nonmonotone}
Let $n=1$, $K=[-1,1]$, $g(u)=1/(2+|u|)$, $\Omega(u)=g(u)+K$ and
\[
f(u)=u\big(2+0.2\sin(20\ln(1+|u|))\big).
\]
Since $|g'(u)|\le1/4$, Lemma~\ref{lem:movingset} gives \eqref{eq:moving} with $\mu=1/4$. The function $f$ is $C^1$ with
\(f'(u)=2+0.2\sin\varphi+4\cos\varphi\,\tfrac{|u|}{1+|u|}\), where \(\varphi=20\ln(1+|u|)\). Hence $|f'|\le 6.2$, so $f$ is Lipschitz continuous and (A2) holds. At $\bar u=e^{\pi/4}-1\approx1.193$ we have $\varphi=5\pi$ and $f'(\bar u)=2-4\bar u/(1+\bar u)\approx-0.18<0$, so $f$ is \emph{not} monotone. On the other hand, $u^*=0$ solves \eqref{eq:IQVIP}, because $f(0)=0\in\Omega(0)=[-\tfrac12,\tfrac32]$. Moreover, $f(u)u=u^2(2+0.2\sin\varphi)\ge1.8u^2$ and $|f(u)|\le2.2|u|$. Thus \eqref{eq:smat}--\eqref{eq:calm} hold with $\beta=1.8$ and $L_*=2.2$. With $\alpha=\beta=1.8$ we get $\rho_\alpha=\sqrt{1.6}+0.25\approx1.515<1.8$, so Assumption~\ref{ass:B} holds with $\zeta\approx0.285$ and $\ell\approx3.715$. By Lemma~\ref{lem:key}(d), $u^*=0$ is the unique solution. Global strong monotonicity fails, and so do the hypotheses of \cite{DeyReich2024,TranLe2026Opt}.
\end{example}

\subsection{Stability notions}

Consider an autonomous system
\begin{equation}\label{h1}
	\dot X=G(X),
\end{equation}
where $G:\R^m\to\R^m$ is continuous.
\begin{definition}
	We say that $X^*$ is an equilibrium of \eqref{h1} if $G(X^*)=0$.
\end{definition}

\begin{definition}[{\cite{BhatBernstein2000,Polyakov2012}}]\label{def:stab} Let $X^*$ be an equilibrium of the system \eqref{h1}.
	\begin{enumerate}
		\item [(a)] The equilibrium $X^*$ is \emph{Lyapunov stable} if for every $\varepsilon>0$ there is $\delta>0$ such that every solution with $\nrm{X(0)-X^*}<\delta$ exists for all $t\ge0$ and satisfies $\nrm{X(t)-X^*}<\varepsilon$.
		\item[(b)]  It is \emph{globally finite-time stable} if it is Lyapunov stable and for every $X_0$ there is $T(X_0)<\infty$ such that every solution with $X(0)=X_0$ satisfies $X(t)=X^*$ for all $t\ge T(X_0)$.
		\item [(c)] It is \emph{fixed-time stable} if, in addition, $T_{\max}:=\sup_{X_0}T(X_0)<\infty$.
		\item [(d)] It is \emph{predefined-time stable} with respect to a parameter $T_p>0$ if the system depends on $T_p$ and $T_{\max}\le T_p$ \cite{SanchezTorres2015,SanchezTorres2018}.
	\end{enumerate}
\end{definition}

We shall use the following Lyapunov characterization of fixed-time stability. The first bound is due to Polyakov \cite[Lemma~1]{Polyakov2012} and the second one to Parsegov, Polyakov and Shcherbakov \cite{Parsegov2012}; see also \cite[Theorem~4.1]{TranLe2026Opt}, where both are stated in the present form.

\begin{lemma}[{\cite{Polyakov2012,Parsegov2012}}]\label{lem:polyakov}
Let $X^*$ be an equilibrium of \eqref{h1}. Assume that there exists a continuously differentiable, radially unbounded function $V:\R^m\to\R$ such that $V(X^*)=0$, $V(X)>0$ for all $X\ne X^*$, and
\[
\ip{\nabla V(X)}{G(X)}\le-\big(s_1V(X)^{p_1}+s_2V(X)^{p_2}\big)\qquad\forall\,X\ne X^*,
\]
where $s_1,s_2>0$, $p_1\in(0,1)$ and $p_2>1$. Then $X^*$ is fixed-time stable, and the settling-time function satisfies
\[
T(X_0)\le\frac{1}{s_1(1-p_1)}+\frac{1}{s_2(p_2-1)}\qquad\forall\,X_0\in\R^m .
\]
If, in addition, $p_1=1-q$ and $p_2=1+q$ for some $q\in(0,1)$, then $T(X_0)\le\dfrac{\pi}{2q\sqrt{s_1s_2}}$ for all $X_0\in\R^m$.
\end{lemma}

\section{A second-order fixed-time stable dynamical system}\label{sec:main}

Throughout this section, $\alpha>0$ is fixed and we write $F:=\Fa$. Let $\theta,\lambda>0$, $k_1,k_2>0$, $k_0\ge0$, $r\in(0,1)$ and $d>0$. For $X=(u,v)\in\R^n\times\R^n$ set
\begin{equation}\label{eq:Theta}
\Theta(u,v):=\max\big\{\nrm{F(u)},\ \nrm{F(u)-\lambda v}\big\},\qquad
\psi(u,v):=\begin{cases}k_1\Theta^{-r}+k_2\Theta^{d}+k_0, & \Theta>0,\\ 0,& \Theta=0,\end{cases}
\end{equation}
where $\Theta=\Theta(u,v)$ in the definition of $\psi$. The constant $k_0\ge0$ plays the same role as the additive term $k$ in \cite{NguyenEtAl2026JSC,TranLeVuong2026JOTA,TranEP2026}. It does not affect the settling-time bound below, but it raises the gain uniformly. This speeds up the flow at intermediate distances from the equilibrium, where $k_1\Theta^{-r}+k_2\Theta^{d}$ is smallest. Moreover, the constant-gain system is formally the limiting case $k_1=k_2=0$.
We study the second-order dynamical system
\begin{equation}\label{eq:SODS}
\begin{cases}
\dot u(t)=-\psi\big(u(t),v(t)\big)\,v(t),\\[2pt]
\dot v(t)=\theta\,\psi\big(u(t),v(t)\big)\big(F(u(t))-\lambda v(t)\big),\\[2pt]
u(0)=u_0,\quad v(0)=v_0 .
\end{cases}
\end{equation}
In compact form, \eqref{eq:SODS} reads $\dot X=G(X):=\psi(X)H(X)$, where $H(u,v):=\big(-v,\ \theta(F(u)-\lambda v)\big)$.

\begin{remark}[Heavy-ball interpretation]\label{rem:HB}
If $\psi$ is replaced by a constant $\kappa>0$, then $v=-\dot u/\kappa$, and \eqref{eq:SODS} becomes
\[
\ddot u(t)+\kappa\theta\lambda\,\dot u(t)+\kappa^2\theta\,F(u(t))=0 .
\]
This is the heavy ball with friction \cite{Polyak1964,Alvarez2000,AttouchGoudouRedont2000} driven by the IQVIP residual. The state-dependent gain $\psi$ acts as a state-dependent time rescaling of this inertial flow. It is large far from the equilibrium (the term $k_2\Theta^{d}$) and also near it (the term $k_1\Theta^{-r}$). The first effect removes the dependence of the settling time on the initial state, and the second turns asymptotic convergence into convergence in finite time. Formally, letting $k_1,k_2\to0$ leaves the constant gain $\psi\equiv k_0$, which corresponds to the exponentially stable heavy-ball flow of Proposition~\ref{prop:exp}. System \eqref{eq:SODS} has the same structure as the system (DS1) of \cite{TranEP2026} for equilibrium problems (with $\eta=1$ and $k=0$ there), and it is related to the contraction-type systems of \cite{NguyenEtAl2026JSC,TranLeVuong2026JOTA}.
\end{remark}

\begin{proposition}\label{prop:eq} Assume that  \eqref{eq:moving} and Assumption~\ref{ass:B} hold, and let $X^*:=(u^*,0)$. Then $G(X)=0$ if and only if $X=X^*$. In particular, $\bar u\in S$ if and only if $(\bar u,0)$ is an equilibrium of \eqref{eq:SODS}.
\end{proposition}
\begin{proof}
Let $X=(u,v)$. Suppose first that $\Theta(X)=0$. By \eqref{eq:Theta}, $\psi(X)=0$, hence $G(X)=0$. Moreover, $\Theta(X)=0$ means $F(u)=0$ and $F(u)-\lambda v=0$, so $v=0$ because $\lambda>0$. By Proposition~\ref{prop:zero}, $F(u)=0$ means $u\in S$, and Lemma~\ref{lem:key}(d) gives $u=u^*$. Thus $X=X^*$.

Suppose now that $\Theta(X)>0$. Then $\psi(X)\ge k_1\Theta(X)^{-r}>0$. If we had $G(X)=\psi(X)H(X)=0$, then $H(X)=0$, that is, $v=0$ and $\theta(F(u)-\lambda v)=0$. Since $\theta>0$, this would give $F(u)=0$ and therefore $\Theta(X)=0$, a contradiction. Hence $G(X)\ne0$.

Consequently, $G(X)=0$ if and only if $\Theta(X)=0$, which in turn holds if and only if $X=X^*$; note that $\Theta(X^*)=\nrm{F(u^*)}=0$. The last statement follows from $S=\{u^*\}$ (Lemma~\ref{lem:key}(d)).
\end{proof}

\subsection{A Lyapunov function}

Let $e:=u-u^*$ and $E:=X-X^*=(e,v)$. We use the quadratic function
\begin{equation}\label{eq:V}
V(X):=\tfrac12\nrm{a e-v}^2+\tfrac12\nrm{v}^2,\qquad a:=\theta\lambda .
\end{equation}
Its matrix with respect to $(e,v)$ is $\begin{pmatrix}a^2/2&-a/2\\-a/2&1\end{pmatrix}\otimes I_n$, whose eigenvalues are
\begin{equation}\label{eq:lminmax}
\lambda_{\min}:=\tfrac14\big(a^2+2-\sqrt{a^4+4}\big)>0,\qquad \lambda_{\max}:=\tfrac14\big(a^2+2+\sqrt{a^4+4}\big).
\end{equation}
Indeed, $V(X)=\frac{a^2}{2}\nrm e^2-a\ip{e}{v}+\nrm v^2$. The $2\times2$ matrix above has trace $\frac{a^2}2+1$ and determinant $\frac{a^2}{2}-\frac{a^2}{4}=\frac{a^2}{4}$. Its eigenvalues are therefore the roots of $\sigma^2-(\frac{a^2}{2}+1)\sigma+\frac{a^2}4=0$, which are the numbers in \eqref{eq:lminmax}. Moreover, $\lambda_{\min}>0$ because $(a^2+2)^2-(a^4+4)=4a^2>0$. Consequently,
\begin{equation}\label{eq:Vequiv}
\lambda_{\min}\nrm{E}^2\le V(X)\le\lambda_{\max}\nrm{E}^2\qquad\forall\,X .
\end{equation}
Further, define
\begin{equation}\label{eq:omega}
M:=\begin{pmatrix}\theta^2\lambda\zeta&-\theta\ell\\-\theta\ell&\theta\lambda\end{pmatrix},\qquad \omega:=\lambda_{\min}(M)=\tfrac12\Big(\theta^2\lambda\zeta+\theta\lambda-\sqrt{(\theta^2\lambda\zeta-\theta\lambda)^2+4\theta^2\ell^2}\Big).
\end{equation}
The formula for $\omega$ is the smaller root of the characteristic polynomial of the symmetric matrix $M$. Since the diagonal entries of $M$ are positive, $M$ is positive definite, i.e.\ $\omega>0$, if and only if $\det M=\theta^3\lambda^2\zeta-\theta^2\ell^2>0$. Dividing by $\theta^2>0$, this is equivalent to
\begin{equation}\label{eq:param}
\theta\lambda^2\zeta>\ell^2 .
\end{equation}

\begin{lemma}\label{lem:lyap}Assume that \eqref{eq:moving}, Assumption~\ref{ass:B} and \eqref{eq:param} hold. Then, for all $X=(u,v)$,
\begin{equation}\label{eq:VdotH}
\ip{\nabla V(X)}{H(X)}=-\theta^2\lambda\ip{e}{F(u)}+2\theta\ip{v}{F(u)}-\theta\lambda\nrm{v}^2\le-\omega\nrm{E}^2\le-\frac{\omega}{\lambda_{\max}}V(X).
\end{equation}
\end{lemma}
\begin{proof}
Write $X=(u,v)$, $e=u-u^*$, $F=F(u)$ and $p:=ae-v$, so that $V(X)=\frac12\nrm p^2+\frac12\nrm v^2$. Since $p$ depends on $u$ through $ae$ and on $v$ through $-v$, we have
\[
\nabla_uV(X)=a\,p=a(ae-v),\qquad \nabla_vV(X)=-p+v=2v-ae .
\]
Since $H(X)=(-v,\ \theta(F-\lambda v))$, it follows that
\begin{align*}
\ip{\nabla V(X)}{H(X)}&=\ip{a(ae-v)}{-v}+\ip{2v-ae}{\theta(F-\lambda v)}\\
&=-a^2\ip{e}{v}+a\nrm v^2+2\theta\ip{v}{F}-2\theta\lambda\nrm v^2-\theta a\ip{e}{F}+\theta\lambda a\ip{e}{v}\\
&=(\theta\lambda a-a^2)\ip{e}{v}+(a-2\theta\lambda)\nrm v^2-\theta a\ip{e}{F}+2\theta\ip{v}{F}.
\end{align*}
Because $a=\theta\lambda$, the coefficient of $\ip{e}{v}$ vanishes, $a-2\theta\lambda=-\theta\lambda$ and $\theta a=\theta^2\lambda$; this is the identity in \eqref{eq:VdotH}.

To prove the inequality, we use Lemma~\ref{lem:key}(b), which gives $\ip{e}{F}\ge\zeta\nrm e^2$ and hence $-\theta^2\lambda\ip{e}{F}\le-\theta^2\lambda\zeta\nrm e^2$. By the Cauchy--Schwarz inequality and Lemma~\ref{lem:key}(c), $2\theta\ip{v}{F}\le2\theta\nrm v\nrm F\le2\theta\ell\nrm e\nrm v$. Writing $x:=\nrm e$ and $y:=\nrm v$, we obtain
\[
\ip{\nabla V(X)}{H(X)}\le-\theta^2\lambda\zeta\,x^2+2\theta\ell\,xy-\theta\lambda\,y^2=-\begin{pmatrix}x\\y\end{pmatrix}^{\!\top}\!M\begin{pmatrix}x\\y\end{pmatrix} .
\]
Since $M$ is symmetric, $(x,y)M(x,y)^\top\ge\lambda_{\min}(M)(x^2+y^2)=\omega\nrm E^2$, which is the first inequality in \eqref{eq:VdotH}. The second one follows from $V(X)\le\lambda_{\max}\nrm E^2$ in \eqref{eq:Vequiv}, because $\omega>0$ by \eqref{eq:param}.
\end{proof}
The next lemma provides explicit lower and upper bounds for $\Theta(X)$.
\begin{lemma}\label{lem:Theta}Assume that \eqref{eq:moving} and Assumption~\ref{ass:B} hold. Then, for all $X$,
\begin{equation}\label{eq:Thetabounds}
C_l\nrm{X-X^*}\le\Theta(X)\le C_u\nrm{X-X^*},\qquad C_u:=\sqrt{\ell^2+\lambda^2},\quad C_l:=\Big(\frac1{\zeta^2}+\frac4{\lambda^2}\Big)^{-1/2}.
\end{equation}
Moreover, $\nrm{H(X)}\le c_H\nrm{X-X^*}$ with $c_H:=\sqrt{\theta^2\ell^2+(1+\theta\lambda)^2}$.
\end{lemma}
\begin{proof}
Let $X=(u,v)$, $e=u-u^*$ and $E=X-X^*=(e,v)$, so that $\nrm E^2=\nrm e^2+\nrm v^2$. By Lemma~\ref{lem:key}(c), $\nrm{F(u)}\le\ell\nrm e\le C_u\nrm E$. By the triangle inequality and the Cauchy--Schwarz inequality in $\R^2$,
\[
\nrm{F(u)-\lambda v}\le\ell\nrm e+\lambda\nrm v\le\sqrt{\ell^2+\lambda^2}\,\sqrt{\nrm e^2+\nrm v^2}=C_u\nrm E .
\]
Thus both quantities in the maximum defining $\Theta$ are at most $C_u\nrm E$, which gives the upper bound in \eqref{eq:Thetabounds}.

For the lower bound, Lemma~\ref{lem:key}(c) gives $\zeta\nrm e\le\nrm{F(u)}\le\Theta(X)$, so $\nrm e\le\Theta(X)/\zeta$. Moreover, by the triangle inequality,
\[
\lambda\nrm v=\nrm{F(u)-(F(u)-\lambda v)}\le\nrm{F(u)}+\nrm{F(u)-\lambda v}\le2\Theta(X),
\]
so $\nrm v\le2\Theta(X)/\lambda$. Therefore
\[
\nrm E^2=\nrm e^2+\nrm v^2\le\Theta(X)^2\Big(\frac1{\zeta^2}+\frac4{\lambda^2}\Big)=\frac{\Theta(X)^2}{C_l^2}.
\]
Finally, since $H(X)=(-v,\theta(F(u)-\lambda v))$, the same estimates give
\[
\nrm{H(X)}\le\nrm v+\theta\nrm{F(u)-\lambda v}\le\theta\ell\nrm e+(1+\theta\lambda)\nrm v\le c_H\nrm E,
\]
where the Cauchy--Schwarz inequality in $\R^2$ was used in the last step.
\end{proof}

\subsection{Well-posedness}

\begin{theorem}\label{thm:wellposed} Assume that Assumptions~\ref{ass:A} and~\ref{ass:B} and condition \eqref{eq:param} hold. Then, for every $(u_0,v_0)\in\R^n\times\R^n$, system \eqref{eq:SODS} has a unique solution $X\in C^1([0,\infty);\R^{2n})$. Moreover, $t\mapsto V(X(t))$ is nonincreasing.
\end{theorem}
\begin{proof}
Let $D:=\R^{2n}\setminus\{X^*\}$. By Lemma~\ref{lem:Theta}, $\Theta(X)>0$ for $X\in D$ and $\Theta(X^*)=0$.

We first show that $G$ is locally Lipschitz on $D$. By Lemma~\ref{lem:LipF}, $F$ is locally Lipschitz, so $H(u,v)=(-v,\theta(F(u)-\lambda v))$ is locally Lipschitz on $\R^{2n}$. The maps $X\mapsto\nrm{F(u)}$ and $X\mapsto\nrm{F(u)-\lambda v}$ are locally Lipschitz, and so is their maximum $\Theta$. Let $\mathcal K\subset D$ be compact; then $H$ and $\Theta$ are Lipschitz on $\mathcal K$. Since $\Theta$ is continuous and positive on $\mathcal K$, there are $0<m\le M'$ such that $\Theta(\mathcal K)\subseteq[m,M']$. The functions $s\mapsto s^{-r}$ and $s\mapsto s^{d}$ are $C^1$, hence Lipschitz, on $[m,M']$. Therefore $\psi=k_1\Theta^{-r}+k_2\Theta^{d}+k_0$ is Lipschitz and bounded on $\mathcal K$, and so is $H$. As the product of two bounded Lipschitz functions, $G=\psi H$ is Lipschitz on $\mathcal K$. Thus $G$ is locally Lipschitz on $D$.

Next we show that $G$ is continuous at $X^*$, where $G(X^*)=0$. Let $X\in D$ and $\varrho:=\nrm{X-X^*}>0$. By Lemma~\ref{lem:Theta}, $\Theta(X)^{-r}\le C_l^{-r}\varrho^{-r}$, $\Theta(X)^d\le C_u^d\varrho^d$ and $\nrm{H(X)}\le c_H\varrho$. Hence
\[
\nrm{G(X)}=\psi(X)\nrm{H(X)}\le c_H\big(k_1C_l^{-r}\varrho^{1-r}+k_2C_u^{d}\varrho^{1+d}+k_0\varrho\big).
\]
Since the exponents $1-r$, $1+d$ and $1$ are positive, the right-hand side tends to $0$ as $\varrho\to0$. Consequently, $G$ is continuous on $\R^{2n}$.

Now let $X$ be any $C^1$ solution of \eqref{eq:SODS} on an interval $[0,\bar t)$. Since $V$ is a quadratic function, the chain rule, Lemma~\ref{lem:lyap} and $\psi\ge0$ give
\begin{equation}\label{eq:Vdot}
\frac{d}{dt}V(X(t))=\psi(X(t))\,\ip{\nabla V(X(t))}{H(X(t))}\le-\omega\,\psi(X(t))\,\nrm{X(t)-X^*}^2\le0
\end{equation}
(both sides vanish when $X(t)=X^*$). Hence $t\mapsto V(X(t))$ is nonincreasing along every solution.

Since $G$ is continuous, Peano's theorem \cite[Chap.~II]{Hartman2002} yields a solution on a maximal interval $[0,\bar t)$. By \eqref{eq:Vdot} and \eqref{eq:Vequiv},
\[
\lambda_{\min}\nrm{X(t)-X^*}^2\le V(X(t))\le V(X_0)\qquad\forall\,t\in[0,\bar t),
\]
so $X$ remains in a bounded set. If $\bar t$ were finite, the maximal solution would have to leave every compact set as $t\uparrow\bar t$ \cite[Chap.~II, \S3]{Hartman2002}, which is impossible. Hence $\bar t=\infty$.

It remains to prove uniqueness. Let $X$ and $Y$ be two solutions with $X(0)=Y(0)=X_0$. If $X_0=X^*$, then \eqref{eq:Vdot} gives $0\le V(X(t))\le V(X^*)=0$ for all $t\ge0$, and since $V$ vanishes only at $X^*$, we get $X\equiv X^*$; likewise $Y\equiv X^*$. If $X_0\ne X^*$, consider the first hitting times
\[
\tau_X:=\inf\{t\ge0:X(t)=X^*\},\qquad\tau_Y:=\inf\{t\ge0:Y(t)=X^*\},
\]
with $\inf\emptyset=\infty$, and put $\tau:=\min\{\tau_X,\tau_Y\}>0$. On $[0,\tau)$ both solutions stay in the open set $D$, where $G$ is locally Lipschitz, so the Picard--Lindel\"of theorem gives $X=Y$ on $[0,\tau)$. If, say, $\tau_X<\tau_Y$, then by continuity $Y(\tau_X)=X(\tau_X)=X^*$, which contradicts the definition of $\tau_Y$. Hence $\tau_X=\tau_Y=\tau$. If $\tau<\infty$, then $X(\tau)=Y(\tau)=X^*$, and the argument used for $X_0=X^*$, applied from time $\tau$, shows that both solutions stay at $X^*$ afterwards. Therefore $X\equiv Y$.
\end{proof}

\subsection{Fixed-time and predefined-time stability}

\begin{theorem}\label{thm:fixedtime}
Assume that  Assumptions~\ref{ass:A} and~\ref{ass:B} and condition \eqref{eq:param} hold, and let $X^*=(u^*,0)$. Then $X^*$ is a fixed-time stable equilibrium of \eqref{eq:SODS}. More precisely, for every initial condition the unique solution satisfies
\begin{equation}\label{eq:lyapstab}
\nrm{X(t)-X^*}\le\sqrt{\lambda_{\max}/\lambda_{\min}}\;\nrm{X_0-X^*}\qquad\forall\,t\ge0,
\end{equation}
and $X(t)=X^*$ (that is, $u(t)=u^*$ and $v(t)=0$) for all $t\ge T_{\max}$, where
\begin{equation}\label{eq:Tmax}
T_{\max}:=\frac{2}{r\,s_1}+\frac{2}{d\,s_2},\qquad s_1:=\frac{\omega\,k_1}{C_u^{\,r}\,\lambda_{\max}^{1-r/2}},\qquad s_2:=\frac{\omega\,k_2\,C_l^{\,d}}{\lambda_{\max}^{1+d/2}} ,
\end{equation}
with $\omega,\lambda_{\max},C_u,C_l$ given by \eqref{eq:lminmax}, \eqref{eq:omega} and \eqref{eq:Thetabounds}. If $d=r$, the sharper bound
\begin{equation}\label{eq:Tmaxsym}
T_{\max}=\frac{\pi}{r\sqrt{s_1s_2}}=\frac{\pi\,\lambda_{\max}}{r\,\omega\sqrt{k_1k_2}}\Big(\frac{C_u}{C_l}\Big)^{r/2}
\end{equation}
holds.
\end{theorem}
\begin{proof}
Let $X$ be the unique solution given by Theorem~\ref{thm:wellposed}. By \eqref{eq:Vdot}, $t\mapsto V(X(t))$ is nonincreasing, and \eqref{eq:Vequiv} gives
\[
\lambda_{\min}\nrm{X(t)-X^*}^2\le V(X(t))\le V(X_0)\le\lambda_{\max}\nrm{X_0-X^*}^2 ,
\]
which is \eqref{eq:lyapstab}.

We now verify the hypotheses of Lemma~\ref{lem:polyakov}. Let $X\ne X^*$ and $\varrho:=\nrm{X-X^*}>0$. By Lemma~\ref{lem:Theta}, $C_l\varrho\le\Theta(X)\le C_u\varrho$. Since $s\mapsto s^{-r}$ is decreasing, $s\mapsto s^{d}$ is increasing and $k_0\ge0$, we get
\[
\psi(X)=k_1\Theta(X)^{-r}+k_2\Theta(X)^{d}+k_0\ge k_1C_u^{-r}\varrho^{-r}+k_2C_l^{d}\varrho^{d} .
\]
Combining this with Lemma~\ref{lem:lyap},
\[
\ip{\nabla V(X)}{G(X)}=\psi(X)\ip{\nabla V(X)}{H(X)}\le-\omega\psi(X)\varrho^2\le-\omega\Big(k_1C_u^{-r}\varrho^{2-r}+k_2C_l^{d}\varrho^{2+d}\Big).
\]
By \eqref{eq:Vequiv}, $\varrho^2\ge V(X)/\lambda_{\max}$. Since the exponents $1-r/2$ and $1+d/2$ are positive,
\[
\varrho^{2-r}=(\varrho^2)^{1-r/2}\ge\Big(\frac{V(X)}{\lambda_{\max}}\Big)^{1-r/2},\qquad
\varrho^{2+d}=(\varrho^2)^{1+d/2}\ge\Big(\frac{V(X)}{\lambda_{\max}}\Big)^{1+d/2}.
\]
Therefore, with $s_1$ and $s_2$ defined in \eqref{eq:Tmax},
\begin{equation*}
\ip{\nabla V(X)}{G(X)}\le-\Big(s_1V(X)^{1-r/2}+s_2V(X)^{1+d/2}\Big)\qquad\forall\,X\ne X^* .
\end{equation*}
The function $V$ is a quadratic form, hence continuously differentiable; by \eqref{eq:Vequiv}, $V(X^*)=0$, $V(X)>0$ for $X\ne X^*$, and $V(X)\ge\lambda_{\min}\nrm{X-X^*}^2\to\infty$ as $\nrm X\to\infty$. Moreover, solutions of \eqref{eq:SODS} exist globally and are unique by Theorem~\ref{thm:wellposed}. Hence Lemma~\ref{lem:polyakov} applies with $p_1=1-r/2\in(\frac12,1)$ and $p_2=1+d/2>1$. It shows that $X^*$ is fixed-time stable and that $X(t)=X^*$ for all $t\ge T_{\max}$, since
\[
\frac{1}{s_1(1-p_1)}+\frac{1}{s_2(p_2-1)}=\frac{2}{rs_1}+\frac{2}{ds_2}=T_{\max}.
\]
If $d=r$, then $p_1=1-q$ and $p_2=1+q$ with $q=r/2$, and the last part of Lemma~\ref{lem:polyakov} gives the bound $\pi/(2q\sqrt{s_1s_2})=\pi/(r\sqrt{s_1s_2})$. Since
\[
s_1s_2=\frac{\omega^2k_1k_2}{\lambda_{\max}^2}\Big(\frac{C_l}{C_u}\Big)^{r},\qquad\text{we have}\qquad\frac{\pi}{r\sqrt{s_1s_2}}=\frac{\pi\lambda_{\max}}{r\omega\sqrt{k_1k_2}}\Big(\frac{C_u}{C_l}\Big)^{r/2},
\]
which is \eqref{eq:Tmaxsym}.
\end{proof}

\begin{corollary}[Predefined-time stability]\label{cor:predefined}
Under the assumptions of Theorem~\ref{thm:fixedtime} with $d=r$, let $T_p>0$ be prescribed and choose $k_1,k_2>0$ such that
\begin{equation}\label{eq:kpredef}
\sqrt{k_1k_2}\ \ge\ \frac{\pi\,\lambda_{\max}}{r\,\omega\,T_p}\Big(\frac{C_u}{C_l}\Big)^{r/2}.
\end{equation}
Then every trajectory of \eqref{eq:SODS} satisfies $u(t)=u^*$ and $v(t)=0$ for all $t\ge T_p$, whatever the initial condition. Equivalently, if \eqref{eq:SODS} has settling-time bound $T_{\max}$ for gains $(k_1,k_2)$, then replacing $\psi$ by $(T_{\max}/T_p)\psi$ yields a settling-time bound $T_p$.
\end{corollary}
\begin{proof}
The quantities $\omega$, $\lambda_{\max}$, $C_u$ and $C_l$ depend only on $\theta,\lambda,\zeta,\ell$, and not on $k_1,k_2,k_0$. Hence Theorem~\ref{thm:fixedtime} holds for every choice of $k_1,k_2>0$ and $k_0\ge0$. Under \eqref{eq:kpredef}, the bound \eqref{eq:Tmaxsym} gives
\[
T_{\max}=\frac{\pi\lambda_{\max}}{r\omega\sqrt{k_1k_2}}\Big(\frac{C_u}{C_l}\Big)^{r/2}\le T_p ,
\]
so $X(t)=X^*$ for all $t\ge T_{\max}$, and in particular for all $t\ge T_p$.

For the second statement, put $c:=T_{\max}/T_p>0$. Replacing $\psi$ by $c\psi$ amounts to replacing $(k_1,k_2,k_0)$ by $(ck_1,ck_2,ck_0)$. By \eqref{eq:Tmax}, this multiplies $s_1$ and $s_2$ by $c$, so the settling-time bound becomes $T_{\max}/c=T_p$.
\end{proof}

\begin{remark}\label{rem:constants}
\begin{enumerate}[label=(\alph*),leftmargin=*]
\item The constants in \eqref{eq:Tmax}--\eqref{eq:kpredef} depend on the problem only through $\zeta$ and $\ell$, and they do not depend on $k_0$. The settling-time bound decreases when $\zeta$ increases or $\ell$ decreases. Hence the corollary remains valid if $\zeta$ is replaced by any lower bound and $\ell$ by any upper bound, for instance the computable values from \eqref{eq:zetaell}.
\item The bounds are worst-case estimates. In the experiments of Section~\ref{sec:num} the observed settling times are smaller by one to two orders of magnitude.
\item Condition \eqref{eq:param} relates the damping $\theta\lambda$ to the geometry of the problem. For fixed $\theta\lambda$ it holds when $\lambda$ is large enough, and for fixed $\lambda$ when $\theta$ is large enough.
\end{enumerate}
\end{remark}

\begin{remark}[Relation to the quasi-contraction framework of \cite{TranEP2026}]\label{rem:QC}
Theorems~\ref{thm:wellposed}--\ref{thm:fixedtime} use only two properties of the residual $F$: the inequality $\ip{F(u)}{u-u^*}\ge\zeta\nrm{u-u^*}^2$ and the bound $\nrm{F(u)}\le\ell\nrm{u-u^*}$ (together with continuity, and local Lipschitz continuity of $F$ for uniqueness).
\begin{enumerate}[label=(\alph*),leftmargin=*]
\item If $F=\mathrm{Id}-T$ and $T$ is a quasi-contraction at $u^*$ with constant $c_0\in[0,1)$, i.e.\ $\nrm{T(u)-u^*}\le c_0\nrm{u-u^*}$, then both properties hold with $\zeta=1-c_0$ and $\ell=1+c_0$. This is the setting of \cite[Lemma~3.7]{TranEP2026}.
\item Conversely, if both properties hold, then for every $s>0$
\[
\nrm{u-sF(u)-u^*}^2\le(1-2s\zeta+s^2\ell^2)\nrm{u-u^*}^2 .
\]
Hence $\mathrm{Id}-sF$ is a quasi-contraction for $s\in(0,2\zeta/\ell^2)$, with best guaranteed constant $c_0=\sqrt{1-\zeta^2/\ell^2}$ at $s=\zeta/\ell^2$. However, $\mathrm{Id}-F$ itself need not be a quasi-contraction. In Example~\ref{ex:nonmonotone}, $\sup_{u\ne0}|u-\Fa(u)|/|u|\approx1.20$, computed on a logarithmic grid in $10^{-6}\le|u|\le10^{4}$. Thus the results of \cite{TranEP2026}, applied with $T=\mathrm{Id}-\Fa$, do not cover this example without a rescaling, and the guaranteed constant obtained by rescaling, $c_0\approx0.997$, is very close to one. Working directly with the pair $(\zeta,\ell)$ avoids this detour.
\item Our parameter condition \eqref{eq:param}, $\theta\lambda^2\zeta>\ell^2$, uses the exact smallest eigenvalue $\omega$ of $M$ in \eqref{eq:omega}. The corresponding condition in \cite[(4.13)]{TranEP2026}, $\theta\lambda^2\zeta>2\ell^2$, is obtained from Young's inequality and is stronger by a factor of two. In the quasi-contraction case, \eqref{eq:param} reads $\theta\lambda^2(1-c_0)>(1+c_0)^2$.
\end{enumerate}
\end{remark}

\begin{proposition}[Constant gain: exponential stability]\label{prop:exp}
Suppose that Assumptions~\ref{ass:A} and~\ref{ass:B} and condition \eqref{eq:param} are satisfied, and replace $\psi$ in \eqref{eq:SODS} by a constant $\kappa>0$ (formally, $k_1=k_2=0$ and $k_0=\kappa$). Then the system has a unique global solution and
\[
\nrm{X(t)-X^*}\le\sqrt{\lambda_{\max}/\lambda_{\min}}\;e^{-\kappa\omega t/(2\lambda_{\max})}\nrm{X_0-X^*}\qquad\forall\,t\ge0 .
\]
\end{proposition}
\begin{proof}
With $\psi\equiv\kappa$ the system reads $\dot X=\kappa H(X)$. Since $F$ is locally Lipschitz (Lemma~\ref{lem:LipF}), so is $H$, and the Picard--Lindel\"of theorem gives a unique maximal solution on some interval $[0,\bar t)$. As in \eqref{eq:Vdot}, Lemma~\ref{lem:lyap} gives, for $t\in[0,\bar t)$,
\[
\frac{d}{dt}V(X(t))=\kappa\ip{\nabla V(X(t))}{H(X(t))}\le-\frac{\kappa\omega}{\lambda_{\max}}V(X(t)).
\]
Hence $$\frac{d}{dt}\big(e^{\kappa\omega t/\lambda_{\max}}V(X(t))\big)\le0,$$ 
so $$V(X(t))\le e^{-\kappa\omega t/\lambda_{\max}}V(X_0).$$
In particular, $X$ stays in a bounded set by \eqref{eq:Vequiv}, so $\bar t=\infty$.
 Using \eqref{eq:Vequiv},
\[
\lambda_{\min}\nrm{X(t)-X^*}^2\le V(X(t))\le e^{-\kappa\omega t/\lambda_{\max}}\lambda_{\max}\nrm{X_0-X^*}^2 ,
\]
and taking square roots gives the claim.
\end{proof}

Exponential stability of the first-order flow \eqref{eq:nominal} was proved in \cite{DeyReich2024}, and exponential convergence of a second-order flow for IQVIPs, with possibly time-varying coefficients, in \cite{HaiTrinhVuong2026}; both results assume global strong monotonicity and Lipschitz continuity of $f$. Proposition~\ref{prop:exp} gives exponential stability of an inertial flow under the pointwise Assumption~\ref{ass:B} and local Lipschitz continuity of $f$.

\begin{remark}[Special cases]\label{rem:special}
If $\Omega(u)\equiv\Omega$, then $\mu=0$ and Theorems~\ref{thm:wellposed}--\ref{thm:fixedtime} give a second-order fixed-time stable system for IVIPs. In this case \eqref{eq:rho} becomes $\sqrt{L_*^2-2\alpha\beta+\alpha^2}<\beta$, which holds with $\alpha=\beta$ whenever $L_*<\sqrt2\,\beta$. If, in addition, $f=G^{-1}$ for an invertible operator $G$, the same system can be used for the variational inequality $\ip{G(w^*)}{v-w^*}\ge0$ for all $v\in\Omega$, with $w^*=f(u^*)$; compare \cite[Remark~4.1]{TranLe2026Opt}.
\end{remark}

\section{A second system with an extrapolated residual term}\label{sec:tv}

The system \eqref{eq:SODS} has constant coefficients. Following \cite{NguyenEtAl2026JSC,TranLeVuong2026JOTA}, we now consider a second system, which contains an additional extrapolated residual term and whose coefficients may depend on time:
\begin{equation}\label{eq:TV}
\begin{cases}
\dot u(t)=-\Xi\big(t,u(t),v(t)\big)\,v(t),\\[2pt]
\dot v(t)=\Xi\big(t,u(t),v(t)\big)\Big[\theta(t)\big(F(u(t))-\lambda(t)v(t)\big)+\eta(t)\,F\big(u(t)-\lambda(t)v(t)\big)\Big],
\end{cases}
\end{equation}
where $$\Xi(t,u,v)= k_1(t)\Theta_t(u,v)^{-r}+k_2(t)\Theta_t(u,v)^{d}+k_0(t) $$
 if $$\Theta_t(u,v):=
	\max\{\nrm{F(u)},\nrm{F(u)-\lambda(t)v}\}>0
$$ and $\Xi=0$ otherwise.

\noindent  Here $\theta,\eta,k_0\ge0$ and $\lambda,k_1,k_2>0$ are continuous functions, $r\in(0,1)$ and $d>0$. 

The analysis of \cite{NguyenEtAl2026JSC} concerns fixed points of a Lipschitz operator $T$ and is applied with $T:=B:=\mathrm{Id}-F$. It requires a global error bound $c\nrm{u-u^*}\le\nrm{u-B(u)}$ and a Lipschitz constant $L_B$ of $B$ with $L_B<\sqrt{1+c^2}$. For IQVIPs, these quantities are available under global assumptions.

\begin{lemma}\label{lem:LB}
Suppose that $\Omega$ has nonempty, closed and convex values and satisfies \eqref{eq:moving}, and that $f$ is $\beta$-strongly monotone and $L$-Lipschitz continuous on $\R^n$ with $\rho_\alpha<\beta$, where $\rho_\alpha$ is defined by \eqref{eq:rho} with $L_*=L$. Then $B=\mathrm{Id}-\Fa$ is $L_B$-Lipschitz with
\[
L_B:=\sqrt{1-2\beta+L^2}+\rho_\alpha ,
\]
and $\zeta\nrm{u-u^*}\le\nrm{u-B(u)}$ for all $u$, with $\zeta=\beta-\rho_\alpha$.
\end{lemma}
\begin{proof}
Let $u,u'\in\R^n$. Since $B=\mathrm{Id}-\Fa$, the definition \eqref{eq:residual} gives $B(u)-B(u')=T_1+T_2$ with
\[
T_1:=u-u'-\big(f(u)-f(u')\big),\qquad T_2:=\Pj{u}{f(u)-\alpha u}-\Pj{u'}{f(u')-\alpha u'}.
\]
By the global strong monotonicity and Lipschitz continuity of $f$,
\[
\nrm{T_1}^2=\nrm{u-u'}^2-2\ip{f(u)-f(u')}{u-u'}+\nrm{f(u)-f(u')}^2\le(1-2\beta+L^2)\nrm{u-u'}^2 .
\]
The argument of Lemma~\ref{lem:key}(a), with $u^*$ replaced by $u'$ and $L_*$ by $L$, uses only the strong monotonicity and the Lipschitz continuity of $f$ between $u$ and $u'$, which here hold for all pairs of points. Hence $\nrm{T_2}\le\rho_\alpha\nrm{u-u'}$. By the triangle inequality, $\nrm{B(u)-B(u')}\le(\sqrt{1-2\beta+L^2}+\rho_\alpha)\nrm{u-u'}=L_B\nrm{u-u'}$. Finally, $u-B(u)=\Fa(u)$, so the error bound is the lower bound in Lemma~\ref{lem:key}(c).
\end{proof}

\begin{theorem}\label{thm:timevarying} Suppose that the assumptions of Lemma~\ref{lem:LB} hold with $L_B<\sqrt{1+\zeta^2}$. Let $u^*$ be the unique solution of \eqref{eq:IQVIP} (Remark~\ref{rem:B}(b)). Suppose further that the coefficients of \eqref{eq:TV} are constant, with $\lambda>0$, $\theta\ge0$, $\eta\ge0$, $k_0\ge0$, $k_1,k_2>0$ and
\begin{equation}\label{eq:TVcond}
\theta\lambda^2<\frac{2}{L_B^2},\qquad \eta\lambda^2>\frac{2-\theta\lambda^2}{\zeta^2-L_B^2+1},\qquad\text{and}\quad \eta\lambda^2>3\ \text{ if }\theta=0 .
\end{equation}
Then \eqref{eq:TV} has a unique solution on $[0,\infty)$ for every initial condition, and $(u^*,0)$ is a fixed-time stable equilibrium of \eqref{eq:TV}.
\end{theorem}
\begin{proof}
By Lemma~\ref{lem:LB}, $B$ is $L_B$-Lipschitz and satisfies the global error bound with $c=\zeta$, and $L_B<\sqrt{1+c^2}$. With constant coefficients, the coefficient bounds of \cite{NguyenEtAl2026JSC} reduce to $a_1=a_2=\theta\lambda^2$ and $b_1=b_2=\eta\lambda^2$, and the integrals $\int_0^\infty k_i\,dt$ diverge. Hence \eqref{eq:TVcond} is exactly the parameter condition of \cite[Theorem~3.6]{NguyenEtAl2026JSC}, in the form stated in \cite[Assumption~3.3 and Remark~3.6(i)]{TranLeVuong2026JOTA}. The conclusion follows from \cite[Theorem~3.6]{NguyenEtAl2026JSC} applied with $T:=B$.
\end{proof}

\begin{remark}
Theorem~\ref{thm:timevarying} is stated for constant coefficients only. The result of \cite{NguyenEtAl2026JSC} is formulated for time-varying coefficients, and the same reduction $T=B$ can be used under the conditions imposed there. The theorem needs \emph{global} strong monotonicity of $f$ and the compatibility condition $L_B<\sqrt{1+\zeta^2}$. For Example~2.1 of \cite{TranLe2026Opt} ($f(u)=3u+1$, $\Omega(u)=\frac1{2+|u|}+[-1,1]$, $\alpha=\beta=L=3$, $\mu=\frac14$) one finds $\zeta=2.75$ and $L_B=2.25<\sqrt{1+\zeta^2}\approx2.93$, so the theorem applies. The compatibility condition can fail even when Assumption~\ref{ass:B} holds; this is the case in Example~\ref{ex:num2}. Theorems~\ref{thm:wellposed}--\ref{thm:fixedtime} do not need it, and their proofs are self-contained.
\end{remark}

\section{Discretization}\label{sec:disc}

\subsection{Clipped Euler schemes and linear convergence}

Near $X^*$ the gain $\psi$ blows up like $\Theta^{-r}$, and far from $X^*$ it grows like $\Theta^{d}$. With a fixed step $h$, the explicit Euler step $h\psi(X_i)$ may therefore become too large. Following \cite{TranLeVuong2026JOTA}, we clip the step at a level $\bar\tau>0$. We consider an explicit (E) and a semi-implicit (SI) variant.

\begin{algorithm}[ht]
\caption{Clipped Euler schemes for \eqref{eq:SODS}}\label{alg:SO}
\KwIn{$u_0,v_0\in\R^n$; $\alpha,\theta,\lambda,k_1,k_2>0$, $k_0\ge0$; $r\in(0,1)$, $d>0$; base step $h>0$; clipping level $\bar\tau>0$.}
\For{$i=0,1,2,\dots$}{
compute $F_i:=\Fa(u_i)=f(u_i)-P_{\Omega(u_i)}\big(f(u_i)-\alpha u_i\big)$ and $\Theta_i:=\max\{\nrm{F_i},\nrm{F_i-\lambda v_i}\}$\;
\lIf{$\Theta_i=0$}{\textbf{stop}: $u_i$ solves \eqref{eq:IQVIP}}
$\tau_i:=\min\{h\,(k_1\Theta_i^{-r}+k_2\Theta_i^{d}+k_0),\ \bar\tau\}$\;
\textbf{(E)}\quad $u_{i+1}:=u_i-\tau_i v_i$,\qquad $v_{i+1}:=v_i+\tau_i\theta(F_i-\lambda v_i)$\;
\textbf{(SI)}\quad $v_{i+1}:=v_i+\tau_i\theta(F_i-\lambda v_i)$,\qquad $u_{i+1}:=u_i-\tau_i v_{i+1}$\;
}
\end{algorithm}

\begin{remark}[Inertial projection form]\label{rem:inertial}
If $\tau_i\equiv\tau$ is constant (for example, $h\ge\bar\tau/(\psi_*+k_0)$ with $\psi_*$ as in \eqref{eq:psistar}, so that $\tau_i=\bar\tau$ for all $i$), the SI variant can be written as
\[
u_{i+1}=u_i+(1-\tau\theta\lambda)(u_i-u_{i-1})-\tau^2\theta\Big(f(u_i)-P_{\Omega(u_i)}\big(f(u_i)-\alpha u_i\big)\Big),\qquad i\ge1 .
\]
This is an inertial (heavy-ball) projection method for \eqref{eq:IQVIP} with momentum $1-\tau\theta\lambda$ and step size $\tau^2\theta$. It has the same form as the inertial projection algorithm of \cite{HaiTrinhVuong2026}, with $\sigma=\tau\theta\lambda$ and step size $\tau^2\theta$ in the notation used there, where linear convergence is proved for constant parameters under global strong monotonicity and Lipschitz continuity of $f$. In particular, if $\tau\theta\lambda=1$, the momentum vanishes and the SI variant is exactly the projection method $u_{i+1}=u_i-s\,\Fa(u_i)$ of \cite{DeyReich2024,ThanhVuong2025} with step size $s=\tau^2\theta=\tau/\lambda$. Conversely, given a momentum $\gamma\in[0,1)$ and a step size $s>0$, the choice $\lambda=1$, $\bar\tau=s/(1-\gamma)$ and $\theta=(1-\gamma)^2/s$ gives momentum $\gamma$ and step size $s$. Thus the SI schemes with constant step form a two-parameter family that contains the projection method, and any step size that is good for the projection method is also available to the SI scheme. In the E variant the residual is evaluated at $u_{i-1}$ instead of $u_i$; for $\tau\theta\lambda=1$ it becomes the delayed projection method $u_{i+1}=u_i-s\,\Fa(u_{i-1})$, which typically tolerates only smaller step sizes.
\end{remark}
Let
\begin{equation}\label{eq:psistar}
\psi_*:=\min_{s>0}\big(k_1s^{-r}+k_2s^{d}\big)=k_1^{\frac{d}{r+d}}k_2^{\frac{r}{r+d}}\Big[\big(\tfrac dr\big)^{\frac r{r+d}}+\big(\tfrac rd\big)^{\frac d{r+d}}\Big],\qquad \tau_{\min}:=\min\{h(\psi_*+k_0),\bar\tau\},
\end{equation}
so that $\tau_{\min}\le\tau_i\le\bar\tau$ whenever $\Theta_i>0$. Define the step thresholds
\begin{equation}\label{eq:tauhat}
\hat\tau_{E}:=\frac{\omega}{\theta^2\max\{3\ell^2,2\lambda^2\}},\qquad
\hat\tau_{SI}:=\min\Big\{1,\ \hat\tau_E,\ \frac{\omega}{4\lambda_{\max}\theta C_u\,(2+2c_H+\theta C_u)}\Big\},
\end{equation}
where $C_u$ and $c_H$ are as in Lemma~\ref{lem:Theta}.

\begin{theorem}[Global linear convergence]\label{thm:linear}
Assume that \eqref{eq:moving}, Assumption~\ref{ass:B} and condition \eqref{eq:param} hold, and let $X_i=(u_i,v_i)$ be generated by Algorithm~\ref{alg:SO}.
\begin{enumerate}[label=(\alph*)]
\item For variant (E) with $0<\bar\tau\le\hat\tau_E$,
\(\nrm{X_i-X^*}\le\sqrt{\lambda_{\max}/\lambda_{\min}}\;q_E^{\,i}\,\nrm{X_0-X^*}\) with $q_E:=\big(1-\tfrac{\tau_{\min}\omega}{2\lambda_{\max}}\big)^{1/2}$.
\item For variant (SI) with $0<\bar\tau\le\hat\tau_{SI}$,
\(\nrm{X_i-X^*}\le\sqrt{\lambda_{\max}/\lambda_{\min}}\;q_{SI}^{\,i}\,\nrm{X_0-X^*}\) with $q_{SI}:=\big(1-\tfrac{\tau_{\min}\omega}{4\lambda_{\max}}\big)^{1/2}$.
\end{enumerate}
In both cases $q\in(0,1)$ does not depend on $X_0$. Consequently, $\nrm{X_i-X^*}\le\varepsilon$ as soon as $i\ge\frac{2}{1-q^2}\ln\big(\sqrt{\lambda_{\max}/\lambda_{\min}}\,\nrm{X_0-X^*}/\varepsilon\big)$.
\end{theorem}
\begin{proof}
Fix $i\ge0$ and write $e_i:=u_i-u^*$, $F_i:=F(u_i)$, $E_i:=X_i-X^*=(e_i,v_i)$, $p_i:=ae_i-v_i$ and $V_i:=V(X_i)=\frac12\nrm{p_i}^2+\frac12\nrm{v_i}^2$. If $\Theta_i=0$, then $X_i=X^*$ by Lemma~\ref{lem:Theta}; the algorithm stops at the solution and, with the convention $X_j:=X^*$ for $j\ge i$, all estimates below hold trivially. Hence we assume $\Theta_i>0$ and write $\tau:=\tau_i$.

The function $s\mapsto k_1s^{-r}+k_2s^d$ has derivative $-rk_1s^{-r-1}+dk_2s^{d-1}$, which vanishes only at $s_0=(rk_1/(dk_2))^{1/(r+d)}$; this point is the global minimizer on $(0,\infty)$, and inserting it gives the closed form in \eqref{eq:psistar}. In particular, $k_1\Theta_i^{-r}+k_2\Theta_i^{d}\ge\psi_*$, so that
\begin{equation}\label{eq:taubounds}
\tau_{\min}=\min\{h(\psi_*+k_0),\bar\tau\}\le\tau=\min\{h(k_1\Theta_i^{-r}+k_2\Theta_i^{d}+k_0),\bar\tau\}\le\bar\tau .
\end{equation}

(a) For the E-scheme we have $e_{i+1}=e_i-\tau v_i$ and $v_{i+1}=v_i+\tau\theta(F_i-\lambda v_i)$. Since $a=\theta\lambda$,
\[
p_{i+1}=ae_{i+1}-v_{i+1}=ae_i-a\tau v_i-v_i-\tau\theta F_i+\tau\theta\lambda v_i=p_i-\tau\theta F_i .
\]
Expanding the squares,
\begin{align*}
\tfrac12\nrm{p_{i+1}}^2&=\tfrac12\nrm{p_i}^2-\tau\theta\ip{p_i}{F_i}+\tfrac12\tau^2\theta^2\nrm{F_i}^2,\\
\tfrac12\nrm{v_{i+1}}^2&=\tfrac12\nrm{v_i}^2+\tau\theta\ip{v_i}{F_i-\lambda v_i}+\tfrac12\tau^2\theta^2\nrm{F_i-\lambda v_i}^2 .
\end{align*}
Using $p_i=ae_i-v_i$ and $a\theta=\theta^2\lambda$, the first-order terms add up to $\tau\big[-\theta^2\lambda\ip{e_i}{F_i}+2\theta\ip{v_i}{F_i}-\theta\lambda\nrm{v_i}^2\big]$. Therefore
\begin{equation}\label{eq:Vdiff}
V_{i+1}-V_i=\tau\Big[-\theta^2\lambda\ip{e_i}{F_i}+2\theta\ip{v_i}{F_i}-\theta\lambda\nrm{v_i}^2\Big]+\frac{\tau^2\theta^2}{2}\Big[\nrm{F_i}^2+\nrm{F_i-\lambda v_i}^2\Big].
\end{equation}
The first bracket equals $\ip{\nabla V(X_i)}{H(X_i)}$ (see \eqref{eq:VdotH}) and is therefore at most $-\omega\nrm{E_i}^2$ by Lemma~\ref{lem:lyap}. For the second bracket, $\nrm{F_i-\lambda v_i}^2\le2\nrm{F_i}^2+2\lambda^2\nrm{v_i}^2$ and $\nrm{F_i}\le\ell\nrm{e_i}$ (Lemma~\ref{lem:key}(c)) give
\[
\nrm{F_i}^2+\nrm{F_i-\lambda v_i}^2\le3\ell^2\nrm{e_i}^2+2\lambda^2\nrm{v_i}^2\le\max\{3\ell^2,2\lambda^2\}\nrm{E_i}^2 .
\]
Since $\tau\le\bar\tau\le\hat\tau_E$, i.e.\ $\tau\theta^2\max\{3\ell^2,2\lambda^2\}\le\omega$, we obtain from \eqref{eq:Vdiff}
\begin{equation}\label{eq:Edecr}
V_{i+1}-V_i\le-\tau\omega\nrm{E_i}^2+\frac{\tau}{2}\,\tau\theta^2\max\{3\ell^2,2\lambda^2\}\nrm{E_i}^2\le-\frac{\tau\omega}{2}\nrm{E_i}^2 .
\end{equation}
By \eqref{eq:Vequiv} and \eqref{eq:taubounds}, $\nrm{E_i}^2\ge V_i/\lambda_{\max}$ and $\tau\ge\tau_{\min}$, so $V_{i+1}\le q_E^2V_i$.

The number $q_E^2$ lies in $(0,1)$. Indeed, $q_E<1$ is clear. Since $M$ is symmetric, its smallest eigenvalue does not exceed its diagonal entry $\theta\lambda$, i.e.\ $\omega\le\theta\lambda$. Hence $$\tau_{\min}\omega\le\hat\tau_E\,\omega\le\omega^2/(2\theta^2\lambda^2)\le\frac12.$$ Moreover, 
$$\lambda_{\max}\ge\frac14(a^2+2+2)\ge1,$$
 so $$\tau_{\min}\omega/(2\lambda_{\max})\le\frac14 \quad  \mbox{  and } \quad  q_E^2\ge\frac34.$$
By induction, $V_i\le q_E^{2i}V_0$ for all $i$, and \eqref{eq:Vequiv} gives
\[
\lambda_{\min}\nrm{X_i-X^*}^2\le V_i\le q_E^{2i}V_0\le q_E^{2i}\lambda_{\max}\nrm{X_0-X^*}^2 ,
\]
which is the bound in (a) after taking square roots.

(b) Let $Y:=X_i+\tau H(X_i)$ be the point produced by the E-scheme from $X_i$ with the same step $\tau$. The SI-scheme computes the same $v_{i+1}$ but uses it in the $u$-update, 
$$u_{i+1}=u_i-\tau v_{i+1}=u_i-\tau v_i-\tau^2\theta(F_i-\lambda v_i).$$ Hence $X_{i+1}=Y+\delta$ with $\delta:=\big(-\tau^2\theta(F_i-\lambda v_i),\,0\big)$, and Lemma~\ref{lem:Theta} gives $\nrm\delta\le\tau^2\theta C_u\nrm{E_i}$. Write $$V(Z)=(Z-X^*)^\top P(Z-X^*),$$
 where $P$ is the symmetric matrix of the quadratic form \eqref{eq:V}, so that $\nrm P=\lambda_{\max}$. Then
\[
V(Y+\delta)=V(Y)+2(Y-X^*)^\top P\delta+\delta^\top P\delta\le V(Y)+2\lambda_{\max}\nrm{Y-X^*}\nrm\delta+\lambda_{\max}\nrm\delta^2 .
\]
Since $\tau\le\hat\tau_{SI}\le1$, Lemma~\ref{lem:Theta} gives $$\nrm{Y-X^*}=\nrm{E_i+\tau H(X_i)}\le(1+c_H)\nrm{E_i}, \quad  \mbox{ 
 and } \quad \tau^4\le\tau^2.$$ Moreover, \eqref{eq:Edecr} applies to $Y$ because $\tau\le\hat\tau_E$, so 
 $$V(Y)\le V_i-\frac{\tau\omega}{2}\nrm{E_i}^2.$$
  Altogether,
\[
V_{i+1}\le V_i-\frac{\tau\omega}{2}\nrm{E_i}^2+\tau^2\lambda_{\max}\theta C_u\big(2+2c_H+\theta C_u\big)\nrm{E_i}^2\le V_i-\frac{\tau\omega}{4}\nrm{E_i}^2 ,
\]
where the last inequality uses $\tau\le\omega/\big(4\lambda_{\max}\theta C_u(2+2c_H+\theta C_u)\big)$. As in (a), this yields $V_{i+1}\le q_{SI}^2V_i$ with $q_{SI}^2\in[\frac78,1)$, and the bound in (b) follows in the same way.

Finally, since $1-x\le e^{-x}$, we have $q^i=\big(1-(1-q^2)\big)^{i/2}\le e^{-i(1-q^2)/2}$ in both cases, which gives the stated iteration count.
\end{proof}

\begin{remark}
\begin{enumerate}[label=(\alph*),leftmargin=*]
\item Theorem~\ref{thm:linear} uses only \eqref{eq:moving} and Assumption~\ref{ass:B}; local Lipschitz continuity of $f$ is not needed for the discrete iteration. Hence it covers non-monotone operators such as the one in Example~\ref{ex:nonmonotone}.
\item The thresholds \eqref{eq:tauhat} are conservative. In particular, $\hat\tau_{SI}$ comes from treating the SI-update as a perturbation of the E-update. In practice much larger values of $\bar\tau$ work well; see Section~\ref{sec:num}.
\end{enumerate}
\end{remark}

\subsection{Practical fixed-time approximation of the unclipped Euler scheme}

Consider the plain explicit Euler scheme with step $h>0$,
\begin{equation}\label{eq:Euler}
X_{i+1}=X_i+h\,G(X_i)=X_i+h\,\psi(X_i)H(X_i),\qquad t_i:=ih .
\end{equation}

\begin{theorem}\label{thm:practical}
Suppose that the assumptions of Theorem~\ref{thm:fixedtime} hold, and let $T_{\max}$ be given by \eqref{eq:Tmax}. Fix $X_0\in\R^{2n}$, a horizon $\nu>T_{\max}$ and $\varepsilon>0$. Then there exists $h^*>0$ such that, for every $h\in(0,h^*]$, the iterates of \eqref{eq:Euler} satisfy $\nrm{u_i-u^*}+\nrm{v_i}\le\varepsilon$ for all $i$ with $T_{\max}\le t_i\le\nu$. In particular, with $i_h:=\lceil T_{\max}/h\rceil$, we have $\nrm{X_{i_h}-X^*}\le\varepsilon$.
\end{theorem}
\begin{proof}
Let $X(\cdot)$ be the unique solution of \eqref{eq:SODS} with $X(0)=X_0$ (Theorem~\ref{thm:wellposed}), and let $X_h$ be the Euler polygon, i.e.\ the piecewise linear function with $X_h(t_i)=X_i$ that is linear on each $[t_i,t_{i+1}]$. We claim that $X_h\to X$ uniformly on $[0,\nu]$ as $h\downarrow0$.

Let $\mathcal B$ be the closed ball in $\R^{2n}$ with centre $0$ and radius $\varrho_0:=1+\max_{t\in[0,\nu]}\nrm{X(t)}$. Since $G$ is continuous on $\R^{2n}$, we have $\nrm G\le m$ on $\mathcal B$ for some $m>0$. Let $\nu_h\in(0,\nu]$ be the largest time such that $X_h([0,\nu_h])\subseteq\mathcal B$. On $[0,\nu_h]$ every slope of $X_h$ is a value of $G$ at a node in $\mathcal B$, so $X_h$ is $m$-Lipschitz there. Set $Y_h(t):=X_h(\min\{t,\nu_h\})$ for $t\in[0,\nu]$.

Suppose that the claim fails. Then there are $\epsilon_0>0$ and $h_j\downarrow0$ with $\sup_{[0,\nu]}\nrm{X_{h_j}-X}\ge\epsilon_0$ for all $j$. The functions $Y_{h_j}$ are uniformly bounded and $m$-Lipschitz, so by the Arzel\`a--Ascoli theorem we may assume, after passing to a subsequence, that $Y_{h_j}\to Y$ uniformly on $[0,\nu]$ and $\nu_{h_j}\to\bar\nu\in[0,\nu]$. For $t\in[0,\nu_{h_j}]$,
\[
X_{h_j}(t)=X_0+\int_0^tG\big(X_{h_j}(\pi_j(s))\big)\,ds,\qquad \pi_j(s):=h_j\lfloor s/h_j\rfloor ,
\]
and $\nrm{X_{h_j}(\pi_j(s))-X_{h_j}(s)}\le mh_j$. Since $G$ is uniformly continuous on $\mathcal B$, letting $j\to\infty$ gives $Y(t)=X_0+\int_0^tG(Y(s))\,ds$ for $t\in[0,\bar\nu]$. By uniqueness (Theorem~\ref{thm:wellposed}), $Y=X$ on $[0,\bar\nu]$. If $\nu_{h_j}<\nu$ for infinitely many $j$, then $\nrm{Y_{h_j}(\nu_{h_j})}=\varrho_0$ for these $j$, and in the limit $\nrm{X(\bar\nu)}=\nrm{Y(\bar\nu)}=\varrho_0$, which contradicts the choice of $\varrho_0$. Hence $\nu_{h_j}=\nu$ for all large $j$, so $X_{h_j}=Y_{h_j}\to X$ uniformly on $[0,\nu]$, a contradiction. This proves the claim; compare \cite[Chap.~II]{Hartman2002} and \cite[Lemma~5.1]{TranLeVuong2026JOTA}.

Hence there exists $h_0>0$ such that
\[
\sup_{t\in[0,\nu]}\nrm{X_h(t)-X(t)}\le\frac{\varepsilon}{\sqrt2}\qquad\forall\,h\in(0,h_0].
\]
Put $h^*:=\min\{h_0,\nu-T_{\max}\}>0$ and let $h\in(0,h^*]$. If $T_{\max}\le t_i\le\nu$, then $X(t_i)=X^*$ by Theorem~\ref{thm:fixedtime}, and the Cauchy--Schwarz inequality in $\R^2$ gives
\[
\nrm{u_i-u^*}+\nrm{v_i}\le\sqrt2\,\nrm{X_i-X^*}=\sqrt2\,\nrm{X_h(t_i)-X(t_i)}\le\varepsilon .
\]
Finally, by the definition of the ceiling function, $T_{\max}\le t_{i_h}<T_{\max}+h\le T_{\max}+h^*\le\nu$, so the previous estimate applies to $i=i_h$.
\end{proof}

\begin{remark}
The step bound $h^*$ in Theorem~\ref{thm:practical} may depend on $X_0$. The theorem does not claim exact convergence in finitely many steps, nor that the iterates remain close to $X^*$ beyond the horizon $\nu$; compare the discussion of consistent discretizations in \cite{Polyakov2019,TranLeVuong2026JOTA}. For uniform-in-time guarantees, the clipped schemes of Theorem~\ref{thm:linear} should be used.
\end{remark}

\section{Numerical experiments}\label{sec:num}

All computations were performed in Python (NumPy/SciPy). Continuous-time trajectories were computed with the adaptive Runge--Kutta method DOP853 (relative and absolute tolerances $10^{-11}$ and $10^{-14}$). We compare the following methods:
\begin{itemize}[leftmargin=*]
\item \textbf{PM}: the projection method $u_{i+1}=u_i-\tau\Fa(u_i)$ \cite{DeyReich2024,ThanhVuong2025};
\item \textbf{FT1}: the forward Euler discretization of the first-order fixed-time system of \cite{TranLe2026Opt}, $u_{i+1}=u_i-h\big(a_1\nrm{\Fa(u_i)}^{r_1-1}+a_2\nrm{\Fa(u_i)}^{r_2-1}\big)\Fa(u_i)$ with $a_1=a_2=1$ and $r_2=1.5$;
\item \textbf{SO-E} and \textbf{SO-SI}: Algorithm~\ref{alg:SO} with $k_1=k_2=1$, $k_0=0$, $r=d=0.5$ and $h=0.05$.
\end{itemize}
Each method needs one evaluation of $\Fa$ (one evaluation of $f$ and one projection) per iteration. Since $u$ is the unknown of \eqref{eq:IQVIP} and $v$ is an auxiliary variable, we measure the accuracy of all methods by $\nrm{u_i-u^*}$. When we report ``tuned'' results, the parameters of each method were selected by a grid search that minimizes the number of iterations needed to reach $\nrm{u_i-u^*}\le10^{-10}$ from the origin. The grids are given in the examples.

\begin{figure}[ht]
\centering
\includegraphics[width=\textwidth]{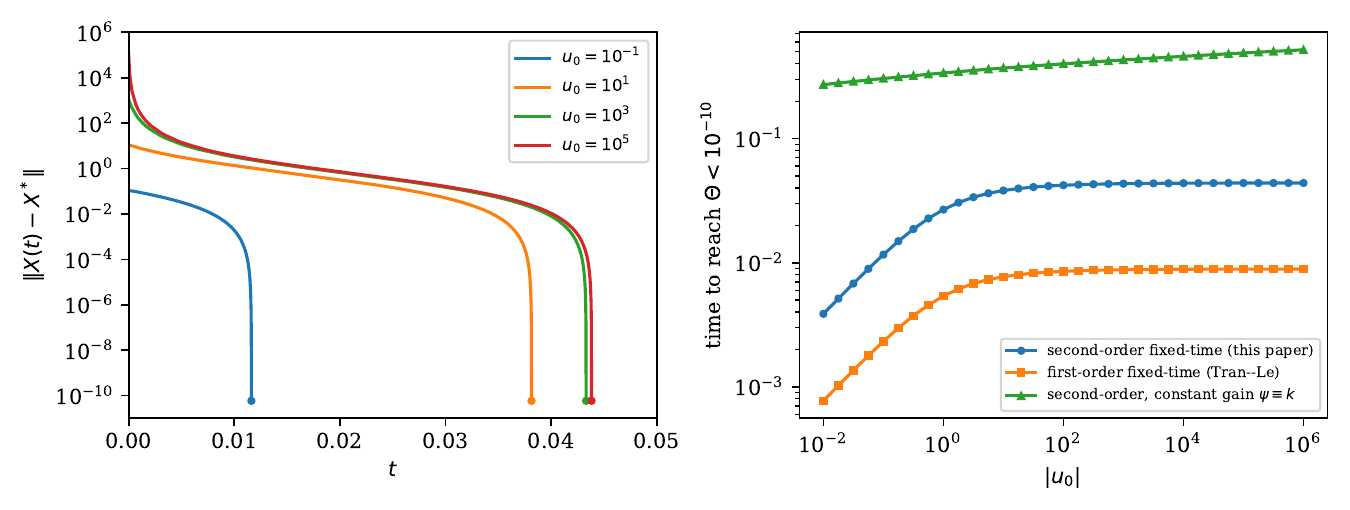}
\caption{Example~\ref{ex:num1}. Left: $\nrm{X(t)-X^*}$ along trajectories of \eqref{eq:SODS} for several initial conditions $(u_0,-u_0/2)$; dots mark the time at which $\Theta<10^{-10}$. Right: time to reach $\Theta<10^{-10}$ as a function of $|u_0|$ (maximum over $\pm u_0$).}\label{fig:ex1}
\end{figure}

\begin{example}[Fixed-time behaviour for a non-monotone operator]\label{ex:num1}
We consider the IQVIP of Example~\ref{ex:nonmonotone} with $\alpha=1.8$, $\lambda=5$, $\theta=6$, $r=d=0.5$ and $k_0=0$. Then $\theta\lambda^2\zeta\approx42.8>\ell^2\approx13.8$, so \eqref{eq:param} holds, and $\omega\approx15.95$, $\lambda_{\max}\approx450.5$, $C_u\approx6.23$, $C_l\approx0.283$. For $k_1=k_2=1$, \eqref{eq:Tmaxsym} gives $T_{\max}\approx384$. To obtain the predefined time $T_p=2$, we take $k_1=k_2=k\approx192.1$ according to \eqref{eq:kpredef}. We integrate \eqref{eq:SODS} from $(u_0,v_0)=(\pm s,\mp s/2)$ for $33$ values of $s$ between $10^{-2}$ and $10^{6}$ and record the first time at which $\Theta(X(t))<10^{-10}$. For comparison, we also integrate (i) the first-order fixed-time flow of \cite{TranLe2026Opt} with the same gains $a_1=a_2=k$ and exponents $r_1=0.5$, $r_2=1.5$, and (ii) system \eqref{eq:SODS} with the constant gain $\psi\equiv k$, which is exponentially stable by Proposition~\ref{prop:exp}.

Figure~\ref{fig:ex1} shows the results. Every trajectory of \eqref{eq:SODS} reaches the solution, and the error drops to zero abruptly, as expected from finite-time convergence. The settling time increases with $|u_0|$ but levels off at about $0.044$ for $|u_0|\ge10^2$. This is far below the predefined bound $T_p=2$ and illustrates that the settling time is bounded independently of the initial condition. The first-order fixed-time flow shows the same plateau (at about $0.009$ for these gains). The exponentially stable flow with constant gain needs a time that keeps growing logarithmically with $|u_0|$ (from $0.27$ to $0.52$ over the tested range). This growth is the behaviour that fixed-time stability rules out.
\end{example}

\begin{figure}[ht]
\centering
\includegraphics[width=\textwidth]{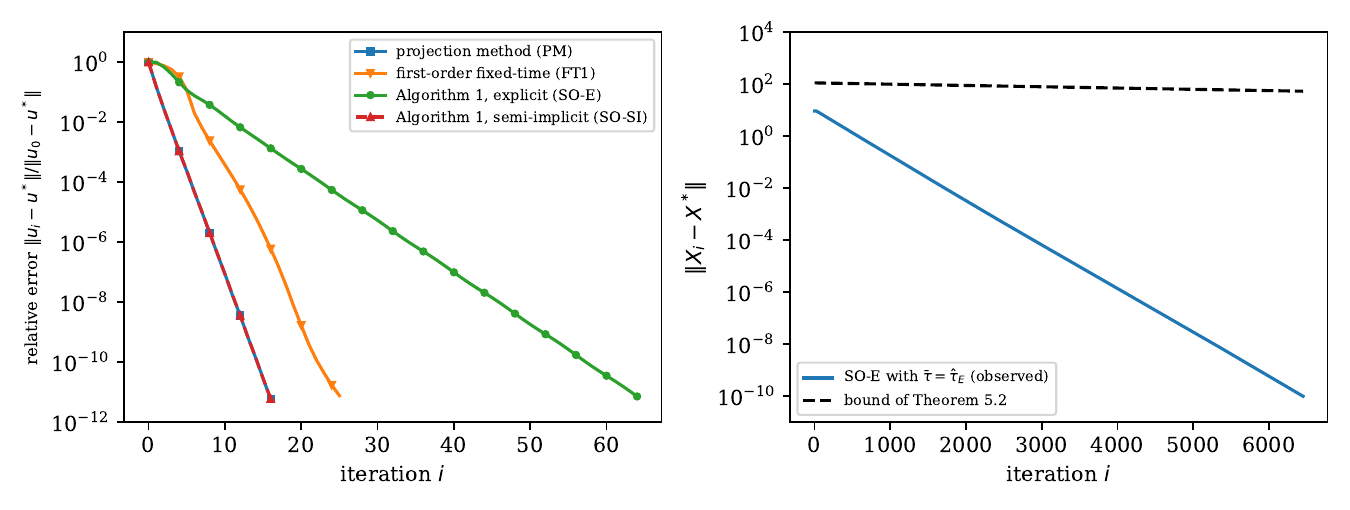}
\caption{Example~\ref{ex:num2}. Left: relative error $\nrm{u_i-u^*}/\nrm{u_0-u^*}$ for the tuned methods from $u_0=0$ (the curves of PM and SO-SI coincide). Right: SO-E with the theoretical clipping level $\bar\tau=\hat\tau_E$ and the bound $\sqrt{\lambda_{\max}/\lambda_{\min}}\,q_E^{\,i}\nrm{X_0-X^*}$ of Theorem~\ref{thm:linear}.}\label{fig:ex2}
\end{figure}

\begin{example}[A moving-box IQVIP in $\R^{50}$]\label{ex:num2}
Let $n=50$ and $f(u)=Mu+q$ with $M=D+S$. Here $D$ is diagonal with entries in $[1,1.2]$ (and $D_{11}=1$), $S$ is skew-symmetric with $\nrm{S}=0.3$, and $q$ is a random Gaussian vector (scaled by $2$). The constraint mapping is $\Omega(u)=g(u)+K$ with $K=[-0.5,1]^{50}$ and $g(u)=0.1\tanh(Qu)$, where $Q$ is a random orthogonal matrix and $\tanh$ acts componentwise. Then $g$ is $0.1$-Lipschitz, so \eqref{eq:moving} holds with $\mu=0.1$ (Lemma~\ref{lem:movingset}). The operator $f$ is globally $\beta$-strongly monotone and $L$-Lipschitz with $\beta=\lambda_{\min}\big(\tfrac{M+M^\top}2\big)=1$ and $L=\nrm M\approx1.213$. With $\alpha=\beta$ we get $\rho_\alpha\approx0.786<1$, $\zeta\approx0.214$ and $\ell\approx1.999$. The solution $u^*$, computed by PM to a residual below $10^{-14}$, has $21$ components at which the lower bound of $\Omega(u^*)$ is active and $15$ at which the upper bound is active. In this example the compatibility condition of Theorem~\ref{thm:timevarying} fails ($L_B\approx1.47>\sqrt{1+\zeta^2}\approx1.02$), whereas Theorems~\ref{thm:fixedtime} and~\ref{thm:linear} apply.

\emph{Theoretical parameters.} With $\lambda=3$ and $\theta=4$, condition \eqref{eq:param} holds ($\theta\lambda^2\zeta\approx7.69>\ell^2\approx4.00$), and $\omega\approx3.09$, $\lambda_{\max}\approx72.5$, $\hat\tau_E\approx1.07\times10^{-2}$. Running SO-E with $\bar\tau=\hat\tau_E$ from $X_0=0$ gives linear convergence with an observed rate of $0.9961$ per iteration, compared with the guaranteed rate $q_E\approx0.99989$ of Theorem~\ref{thm:linear}; accuracy $\nrm{X_i-X^*}\le10^{-10}$ is reached after $6452$ iterations (Figure~\ref{fig:ex2}, right). The SI threshold is $\hat\tau_{SI}\approx1.6\times10^{-5}$.

\emph{Tuned parameters.} For PM we used $\tau\in[0.02,1.5]$ (step $0.01$), and for FT1 $h\in[10^{-3},1]$ and $r_1\in\{0.5,0.8,0.95\}$. For SO-E and SO-SI we used the heavy-ball parametrization of Remark~\ref{rem:inertial}: $\lambda=1$, $\bar\tau=s/(1-\gamma)$ and $\theta=(1-\gamma)^2/s$, with momentum $\gamma\in\{0,0.05,\dots,0.9\}$ and step size $s\in[0.05,1.5]$ ($59$ values). We took $h=10^3$; since $\psi\ge k_1\Theta^{-r}+k_2\Theta^{d}\ge2$, this gives $\tau_i=\bar\tau$ at every iteration. Table~\ref{tab:ex2} and Figure~\ref{fig:ex2} (left) report the results. On this well-conditioned instance (here $L/\beta\approx1.21$; note that Assumption~\ref{ass:B} always forces $L_*/\beta<\sqrt2$ by Remark~\ref{rem:B}(a)), the best momentum for SO-SI is $\gamma=0$. SO-SI then coincides with PM with step size $s=0.9$ (Remark~\ref{rem:inertial}), and the two methods need the same number of iterations, both from the origin and over the $30$ random starting points. This illustrates the point made in the introduction: since SO-SI contains PM, its tuned version is never worse than tuned PM, up to the resolution of the grids, and the momentum is useful only when the problem calls for it (Example~\ref{ex:num3}). SO-E is slower; for $\gamma=0$ it is the delayed projection method of Remark~\ref{rem:inertial}, whose best step size here is $s=0.275$. The unclipped FT1 scheme is competitive from starting points close to $u^*$, but with a fixed step it diverged from all starting points at distance $10^3$ and $10^6$. The clipped schemes converged from all $30$ starting points. The tuned parameters are chosen empirically and lie outside the range covered by Theorem~\ref{thm:linear}.
\end{example}

\begin{table}[ht]
\centering
\caption{Example~\ref{ex:num2}: iterations to reach $\nrm{u_i-u^*}\le10^{-10}$ with tuned parameters ($\gamma$: momentum, $s$: step size; see Remark~\ref{rem:inertial}). The robustness columns use $30$ random starting points $u_0=u^*+R\xi/\nrm\xi$ ($10$ for each $R\in\{1,10^3,10^6\}$) and $v_0=0$.}\label{tab:ex2}
\small\begin{tabular}{lcccc}
\toprule
Method & tuned parameters & from $u_0=0$ & converged & iterations (min/mean/max)\\
\midrule
PM & $\tau=0.89$ & 16 & 30/30 & 14 / 18.7 / 24\\
FT1 & $h=0.412$, $r_1=0.95$ & 25 & 10/30 & 19 / 19.9 / 20\\
SO-E & $\gamma=0$, $s=0.275$ & 64 & 30/30 & 56 / 74.0 / 93\\
SO-SI & $\gamma=0$, $s=0.9$ & 16 & 30/30 & 14 / 18.8 / 24\\
\bottomrule
\end{tabular}
\end{table}

\begin{figure}[ht]
\centering
\includegraphics[width=\textwidth]{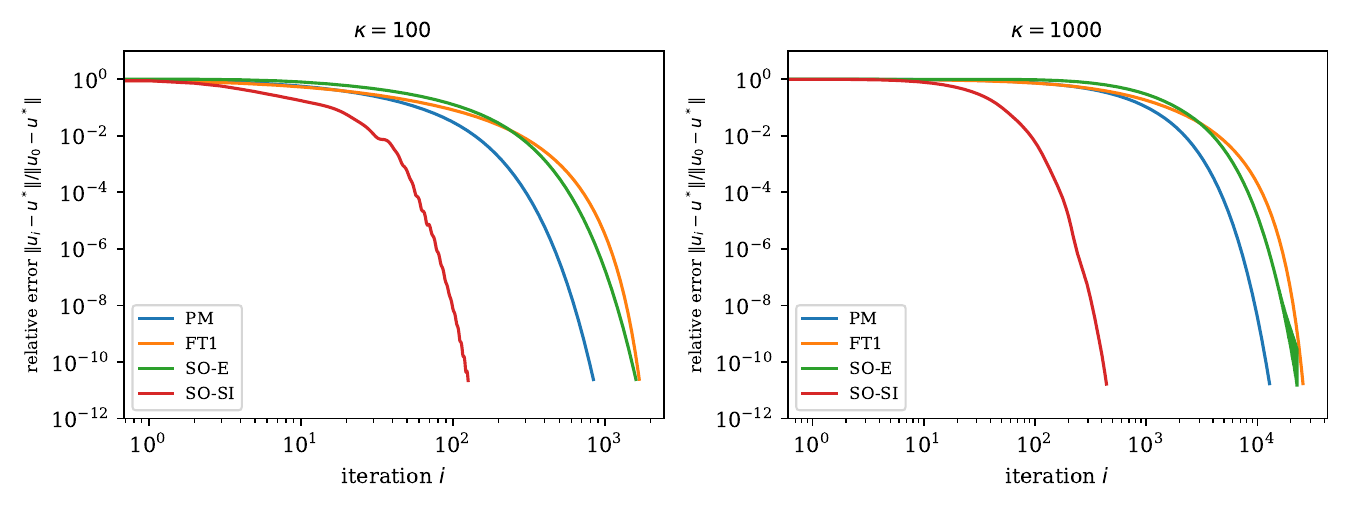}
\caption{Example~\ref{ex:num3}: relative error versus iteration (logarithmic axes) for $\kappa=100$ (left) and $\kappa=1000$ (right).}\label{fig:ex3}
\end{figure}

\begin{example}[Ill-conditioned instances beyond the theory]\label{ex:num3}
To see the effect of inertia, we consider instances that violate Assumption~\ref{ass:B}. Let $n=50$, $f(u)=Mu+q$ with $M=U\,\mathrm{diag}(\sigma_1,\dots,\sigma_{50})\,U^\top+S$. Here $U$ is a random orthogonal matrix, the $\sigma_j$ are geometrically spaced in $[1,\kappa]$, $S$ is skew-symmetric with $\nrm S=0.5$, and $q$ is a Gaussian vector scaled by $5$. The constraint mapping is $\Omega(u)=0.1\tanh(Q_gu)+[-1,1]^{50}$, with $Q_g$ random orthogonal, and we take $\alpha=\sqrt\kappa$. Then $\beta=1$ and $L\ge\kappa$, so $L/\beta>\sqrt2$ and Assumption~\ref{ass:B} fails for $\kappa\in\{10,100,1000\}$. All methods were tuned on the grids $\tau\in[10^{-4},2]$ for PM; $h\in[10^{-5},1]$ and $r_1\in\{0.5,0.8,0.95\}$ for FT1; and, for SO-E and SO-SI with base step $h=0.05$, $\bar\tau\in[10^{-3},2]$, $\lambda\in\{0.1,0.25,0.5,1,2,4\}$, $\theta\in\{0.5,1,2,4,8,16\}$, with at most $5\times10^4$ iterations.

Table~\ref{tab:ex3} and Figure~\ref{fig:ex3} show the results. The semi-implicit scheme SO-SI needs far fewer iterations than all other methods, and the gap widens as $\kappa$ grows: $83$, $126$ and $440$ iterations against $107$, $840$ and $12861$ for PM. From $\kappa=10$ to $\kappa=1000$ the iteration count grows by a factor of about $5$ for SO-SI and about $120$ for PM. By contrast, SO-E is not faster than PM. This agrees with Remark~\ref{rem:inertial}: in SO-E the residual is evaluated at the previous iterate, which cancels the benefit of inertia. A theoretical analysis of this empirically observed acceleration for IQVIPs is an interesting topic for future research.
\end{example}

\begin{table}[ht]
\centering
\caption{Example~\ref{ex:num3}: iterations to reach $\nrm{u_i-u^*}\le10^{-10}$ from $X_0=0$ with tuned parameters (in parentheses: $\tau$ for PM; $(h,r_1)$ for FT1; $(\bar\tau,\lambda,\theta)$ for SO-E and SO-SI).}\label{tab:ex3}
\small
\begin{tabular}{rcccc}
\toprule
$\kappa$ & PM & FT1 & SO-E & SO-SI\\
\midrule
10 & 107 \ (0.191) & 296 \ (0.039, 0.95) & 225 \ (0.081, 1, 8) & \textbf{83} \ (0.122, 0.5, 8)\\
100 & 840 \ (0.018) & 1681 \ (0.0049, 0.95) & 1599 \ (0.037, 4, 2) & \textbf{126} \ (0.181, 2, 1)\\
1000 & 12861 \ (0.0017) & 25705 \ (0.00046, 0.95) & 22725 \ (0.0033, 4, 0.5) & \textbf{440} \ (0.055, 2, 1)\\
\bottomrule
\end{tabular}
\end{table}

\begin{figure}[ht]
\centering
\includegraphics[width=\textwidth]{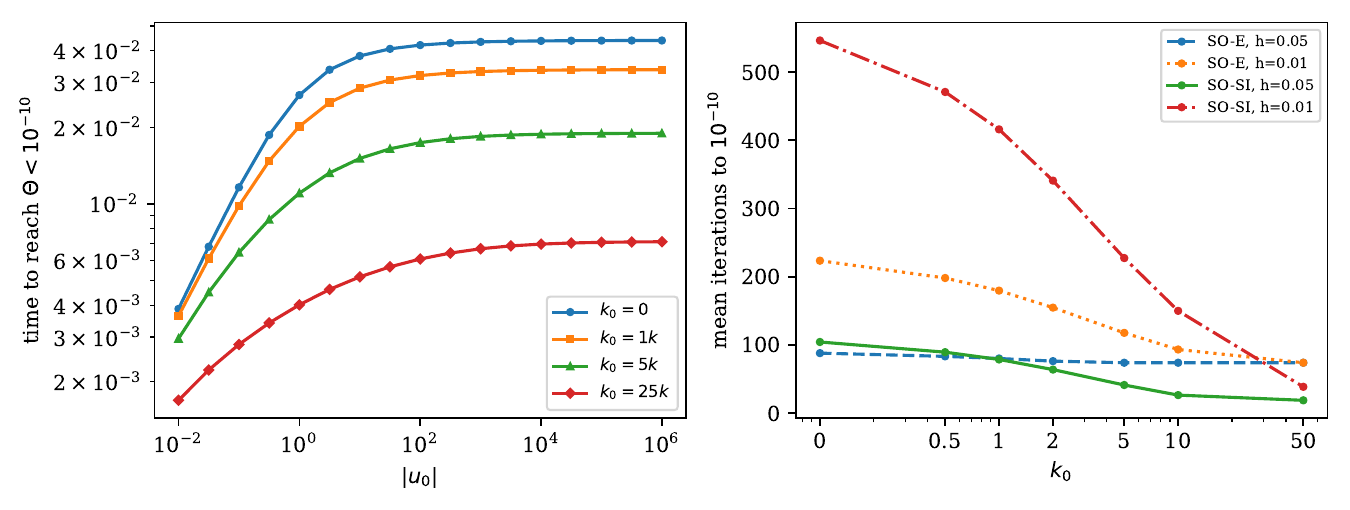}
\caption{Example~\ref{ex:num4}. Left: time to reach $\Theta<10^{-10}$ versus $|u_0|$ for the continuous system with $k_0\in\{0,k,5k,25k\}$ (problem of Example~\ref{ex:num1}). Right: mean number of iterations of Algorithm~\ref{alg:SO} versus $k_0$ (problem of Example~\ref{ex:num2}; the value $k_0=0$ is plotted at the left end of the axis).}\label{fig:ex4}
\end{figure}

\begin{example}[Effect of the additive gain $k_0$]\label{ex:num4}
The constant $k_0\ge0$ in \eqref{eq:Theta} does not enter the settling-time bound of Theorem~\ref{thm:fixedtime} or the rates of Theorem~\ref{thm:linear}, except through $\tau_{\min}$, which can only increase. We examine its practical effect.

\emph{Continuous time.} We repeat the experiment of Example~\ref{ex:num1} (same problem, $\lambda=5$, $\theta=6$, $r=d=0.5$, $k_1=k_2=k\approx192.1$) with $k_0\in\{0,k,5k,25k\}$ and $17$ values of $|u_0|$ between $10^{-2}$ and $10^6$. Figure~\ref{fig:ex4} (left) shows the results. For every $k_0$ the settling time saturates as $|u_0|$ grows, as predicted by Theorem~\ref{thm:fixedtime}. The plateau decreases from about $0.044$ ($k_0=0$) to $0.034$, $0.019$ and $0.0071$ for $k_0=k$, $5k$ and $25k$, respectively. Part of this gain simply reflects the larger overall gain; the point is that $k_0$ speeds up the flow at intermediate distances, where $k_1\Theta^{-r}+k_2\Theta^d$ is smallest, without changing the fixed-time structure.

\emph{Discrete time.} For the problem of Example~\ref{ex:num2}, we run SO-E and SO-SI with the tuned parameters of Table~\ref{tab:ex2}, that is, $\lambda=1$ and $(\bar\tau,\theta)\approx(0.275,3.64)$ for SO-E and $(0.9,1.11)$ for SO-SI, together with $k_1=k_2=1$, $r=d=0.5$, base steps $h\in\{0.05,0.01\}$ and $k_0\in\{0,0.5,1,2,5,10,50\}$. We use $15$ starting points ($5$ at each distance $R\in\{1,10^3,10^6\}$ from $u^*$, with $v_0=0$). Figure~\ref{fig:ex4} (right) reports the mean number of iterations needed to reach $\nrm{u_i-u^*}\le10^{-10}$. With $k_0=0$ the step $\tau_i=\min\{h\psi(X_i),\bar\tau\}$ is often below $\bar\tau$, and $k_0$ has a strong effect. For $h=0.05$, the mean iteration count drops from $104.3$ to $18.8$ for SO-SI and from $88.0$ to $73.9$ for SO-E as $k_0$ increases from $0$ to $50$; for $h=0.01$ it drops from $546.3$ to $38.6$ and from $223.5$ to $73.9$, respectively. Once $k_0$ is so large that $\tau_i=\bar\tau$ at every iteration (for SO-E with $h=0.05$ this happens from $k_0=5$ on), the scheme becomes the constant-step scheme of Table~\ref{tab:ex2} and the count no longer changes. In practice, a positive $k_0$ thus makes the choice of the base step $h$ less critical.
\end{example}

\section{Conclusions}\label{sec:concl}

We have proposed two second-order dynamical systems for inverse quasi-variational inequality problems. The first one, with constant coefficients, combines the projection residual of the problem with an inertial (heavy-ball) structure and a state-dependent gain. Using an explicit quadratic Lyapunov function, we proved existence and uniqueness of global trajectories, fixed-time convergence with an explicit settling-time bound, and predefined-time convergence for a suitable choice of the gains. Strong monotonicity and calmness of the operator are required only at the solution; together with local Lipschitz continuity of the operator and a Lipschitz-type moving-set condition, this covers some non-monotone operators. The fixed-time stability of the second system, for constant coefficients, follows from the fixed-point theory of \cite{NguyenEtAl2026JSC} under global assumptions. On the discrete side, the clipped explicit and semi-implicit Euler schemes converge linearly from any starting point under explicit conditions on the parameters, and the semi-implicit scheme is an inertial projection method. Since the semi-implicit scheme with constant step contains the projection method, its tuned version matched the projection method on a well-conditioned problem, and on ill-conditioned instances beyond the theory it needed far fewer iterations, for example $440$ against $12861$ for $\kappa=1000$.

Compared with the existing dynamical approaches to IQVIPs \cite{DeyReich2024,ThanhVuong2025,TranLe2026Opt,HaiTrinhVuong2026} (Table~\ref{tab:compare}), our results replace global strong monotonicity and global Lipschitz continuity by conditions at the solution and local Lipschitz continuity, replace exponential convergence by fixed- and predefined-time convergence with explicit bounds, and provide clipped inertial discretizations with global linear convergence.

Compared with the equilibrium-problem setting of \cite{TranEP2026}, the main new ingredients are the treatment of the moving constraint set, strong monotonicity and calmness imposed only at the solution and expressed through the pair $(\zeta,\ell)$, and the semi-implicit inertial scheme with clipped adaptive steps and its linear convergence guarantee. Natural directions for future work are sharper discrete Lyapunov functions that enlarge the admissible steps and explain the acceleration observed on ill-conditioned problems, and variable metrics or other residuals that relax the condition $\rho_\alpha<\beta$. Extensions to infinite-dimensional Hilbert spaces, to stochastic or inexact evaluations of $f$, and to consistent discretizations that keep the fixed-time property in discrete time \cite{Polyakov2019} are also of interest.

\subsection*{Funding}

The author received no financial support for the research, authorship, and/or publication of this article.

\subsection*{Competing Interests}

The author declares that there are no competing interests.

\subsection*{Author Contributions}

The author solely contributed to the conceptualization, methodology, theoretical analysis, investigation, and writing of this manuscript. The author read and approved the final manuscript.

\subsection*{Data Availability}

No datasets were generated or analyzed during the current study. Data sharing is not applicable to this article.


\end{document}